\documentclass[10pt,a4paper,twoside]{article}
\usepackage[T1]{fontenc}
\usepackage{lmodern}
\usepackage[width=149mm,height=231mm,centering,headheight=15pt,headsep=7mm,footskip=10mm]{geometry}
\usepackage{amsmath,amssymb,amsthm,mathtools}
\usepackage{microtype,enumitem,needspace,fancyhdr,titlesec}
\usepackage[unicode,hidelinks,bookmarksnumbered,bookmarksopen,bookmarksopenlevel=1,hyperfootnotes=false]{hyperref}
\hypersetup{pdftitle={Besicovitch's 1/2 problem in Hilbert spaces},
  pdfauthor={Zhouzhe Wang and Shiliang Zhao},
  pdfsubject={Lower 1-density and rectifiability in Hilbert spaces},
  pdfkeywords={Besicovitch's 1/2 conjecture, Hausdorff measure, rectifiability, Hilbert spaces, Gaussian width}}
\titleformat{\section}{\centering\large\bfseries}{\thesection.}{0.5em}{}
\titlespacing*{\section}{0pt}{17pt plus 4pt minus 2pt}{9pt plus 2pt minus 1pt}
\newcommand{\introheading}[1]{%
  \par\addvspace{\medskipamount}%
  \noindent\textbf{#1}\par\nobreak\smallskip}
\allowdisplaybreaks[2]
\newtheoremstyle{acta}{8pt plus 2pt minus 1pt}{6pt plus 1pt minus 1pt}
  {\itshape}{\parindent}{\normalfont\scshape}{.}{0.6em}{}
\newtheoremstyle{actadef}{8pt plus 2pt minus 1pt}{6pt plus 1pt minus 1pt}
  {\normalfont}{\parindent}{\normalfont\scshape}{.}{0.6em}{}
\theoremstyle{acta}
\newtheorem{theorem}{Theorem}[section]
\newtheorem{corollary}[theorem]{Corollary}
\newtheorem{proposition}[theorem]{Proposition}
\newtheorem{lemma}[theorem]{Lemma}
\theoremstyle{actadef}
\newtheorem{definition}{Definition}[section]
\newtheorem{problem}[theorem]{Problem}
\newcounter{statementpart}
\renewcommand{\thestatementpart}{(\alph{statementpart})}
\setlist[itemize,1]{before=\usecounter{statementpart},label=\normalfont\thestatementpart,
 leftmargin=2.15em,labelsep=0.55em,topsep=3pt,itemsep=2pt,parsep=0pt,partopsep=0pt}
\newcommand{\proofstep}[1]{\ifhmode\par\fi\ifvmode\smallskip\fi
  \noindent\textit{Part~\ref{#1}.}\enspace\ignorespaces}

\numberwithin{equation}{section}
\newcommand{\R}{\mathbb R}
\newcommand{\N}{\mathbb N}
\newcommand{\Z}{\mathbb Z}
\newcommand{\Q}{\mathbb Q}
\newcommand{\HH}{\mathcal H}
\newcommand{\LL}{\mathcal L}
\newcommand{\dd}{\,\mathrm d}
\newcommand{\norm}[1]{\lVert #1\rVert}
\newcommand{\ip}[2]{\langle #1,#2\rangle_H}
\newcommand{\hn}[1]{\norm{#1}_H}
\newcommand{\ind}{\mathbf{1}}
\DeclareMathOperator{\dist}{dist}
\DeclareMathOperator{\supp}{supp}
\DeclareMathOperator{\Lip}{Lip}
\DeclareMathOperator*{\osc}{osc}

\begin{document}
\thispagestyle{plain}
\begin{center}
{\fontsize{18}{22}\selectfont\bfseries Besicovitch's $\boldsymbol{1/2}$ problem in Hilbert spaces\par}
\vspace{8pt}
by\par
\vspace{9pt}
\begin{minipage}[t]{0.44\linewidth}
\centering
{\large\scshape Zhouzhe Wang\par}
\smallskip
{\small\itshape Peking University\\ Beijing, China\par}
\end{minipage}
\hfill\raisebox{-2pt}{and}\hfill
\begin{minipage}[t]{0.44\linewidth}
\centering
{\large\scshape Shiliang Zhao\par}
\smallskip
{\small\itshape Sichuan University\\ Chengdu, China\par}
\end{minipage}
\end{center}

\begin{abstract}
Let $H$ be a real or complex Hilbert space and let $E\subseteq H$ be a Borel set with $\HH^1(E)<\infty$.
We prove that $E$ is countably $1$-rectifiable if
\[
 \liminf\limits_{r\downarrow0}
 \frac{\HH^1(E\cap B_r(\mathbf{x}))}{2r}>\frac{1}{2}
 \quad\text{for $\HH^1$-almost every $\mathbf{x}\in E$.}
\]
In particular, this settles Besicovitch's $1/2$ conjecture in the plane.
\end{abstract}
\begingroup
\small
\noindent\textit{Keywords.}\enspace Besicovitch's $1/2$ conjecture, Hausdorff measure, rectifiability, Hilbert spaces, Gaussian width.\par
\smallskip
\noindent\textit{2020 Mathematics Subject Classification.}\enspace Primary 28A75. Secondary 28A78, 46C05.\par
\endgroup
\begingroup
\small
\tableofcontents
\endgroup

\section{Introduction}\label{sec:main}

\introheading{The problem and its motivation}

One of our aims is to understand the geometry of submanifolds in infinite-dimensional spaces and to develop a geometric measure theory in this setting.
In~\cite{WYZ}, the first author and his coauthors constructed surface measures on a class of surfaces of finite or infinite codimension in $\ell^2$, using local representations of the surfaces and a given Gaussian product measure.
They also proved analogues of the Gauss--Green and Stokes formulas.
In that work the differentiable structure of the surfaces was given in advance.
If no differentiable structure is assumed, how much of the geometry of a set can one recover from the local behavior of a measure on it?

A first step is to understand the geometry of one-dimensional manifolds in an infinite-dimensional Hilbert space.
Even a smooth curve of finite length need not lie in any finite-dimensional affine subspace.
From the point of view of measure theory, the question is when a set of finite one-dimensional Hausdorff measure can be covered, up to a null set, by countably many Lipschitz curves.
This is the question of $1$-rectifiability (see Definition~\ref{def:rect} and Proposition~\ref{prop:interval}~\ref{it:interval-rect}).

A second motivation is to use measure theory in infinite dimensions to study the geometry of Banach spaces.
In joint work with J.~Yu, F.~Zhang and X.~Zhang~\cite{WYZZZ}, we studied the Lebesgue differentiation theorem for Gaussian measures on infinite-dimensional Hilbert spaces.
The first author subsequently investigated how the validity of this theorem depends on the choice of an equivalent norm~\cite{W}.

These questions led us to reconsider, in the setting of infinite-dimensional spaces, a classical problem posed by Besicovitch in the plane.

Let $(Y,d)$ be a metric space, let $\HH^1$ denote one-dimensional Hausdorff measure on $Y$, and let $E\subseteq Y$ be a Borel set with $\HH^1(E)<\infty$.
For $\mathbf{x}\in Y$ and $r>0$, write $B_r(\mathbf{x})$ and $\overline B_r(\mathbf{x})$ for the open and closed balls of radius $r$ centered at $\mathbf{x}$, respectively.
The \emph{lower $1$-density} of $E$ at $\mathbf{x}$ is
\[
 \Theta_*^1(E,\mathbf{x})\triangleq
 \liminf\limits_{r\downarrow0}\frac{\HH^1(E\cap B_r(\mathbf{x}))}{2r}.
\]
By Kirchheim's density theorem~\cite[pp.~119--120, Theorem~9 and the subsequent remark]{Kir}, if $E$ is countably $1$-rectifiable, then
\begin{equation}\label{eq:intro-density}
 \lim\limits_{r\downarrow0}\frac{\HH^1(E\cap B_r(\mathbf{x}))}{2r}=1
\end{equation}
for $\HH^1$-almost every $\mathbf{x}\in E$.
Conversely, for a given metric space $Y$, how small can we take $\alpha$ and still conclude that $E$ is countably $1$-rectifiable whenever
\[
 \Theta_*^1(E,\mathbf{x})>\alpha
 \quad\text{for $\HH^1$-almost every $\mathbf{x}\in E$?}
\]

In a Banach space, passing to an equivalent norm preserves countable $1$-rectifiability but may change the lower $1$-density of a set.
The question of which norms allow us to take $\alpha=\frac{1}{2}$ thus suggests a measure-theoretic approach to the geometric classification of Banach spaces.

\introheading{Previous results}

For a metric space $(Y,d)$, put
\[
\sigma_1(Y)\triangleq
\inf\limits\left\{
\alpha\geqslant 0\ \middle|\
\begin{array}{@{}l@{}}
 \text{every Borel set }E\subseteq Y\text{ with }\HH^1(E)<\infty\\
 \text{and }\Theta_*^1(E,\mathbf{x})>\alpha\text{ for }\HH^1\text{-almost every }\mathbf{x}\in E\\
 \text{is countably }1\text{-rectifiable}
\end{array}
\right\}.
\]

\begin{itemize}[before={},label=\textbullet,leftmargin=1.5em,itemsep=4pt]
\item In 1928, Besicovitch~\cite[p.~454, remark at the end of \S\,40]{Bes28} proved that if $E$ is a purely $1$-unrectifiable set in the plane, then $\Theta_*^1(E,\mathbf{x})<1-10^{-2576}$ for $\HH^1$-almost every $\mathbf{x}\in E$.
He conjectured that $\Theta_*^1(E,\mathbf{x})\le\frac{1}{2}$ almost everywhere on $E$.

\item In 1938, Besicovitch~\cite[pp.~323--324, Theorems~14 and~15]{Bes} improved the planar upper bound to $\frac{3}{4}$ and restated the conjecture at the end of the paper~\cite[p.~329]{Bes}.

\item In 1939, by analyzing an example of Besicovitch~\cite[pp.~328--329, \S\,19]{Bes}, Dickinson~\cite[pp.~371--373, Chapter~III, Theorems~1 and~2]{Dic} showed that there is a purely $1$-unrectifiable set $F$ in the plane with $\HH^1(F)=1$ and $\Theta_*^1(F,\mathbf{x})=\frac{1}{2}$ for $\HH^1$-almost every $\mathbf{x}\in F$.

\item In 1950, Moore~\cite[p.~332, Theorem~3.8]{Moore} extended the planar bound to Euclidean spaces of arbitrary finite dimension, proving that $\sigma_1(\R^n)\le\frac{3}{4}$ (see also~\cite[p.~279]{PT}).

\item In 1992, Preiss and Ti\v{s}er~\cite[p.~280, main theorem]{PT} proved that $\sigma_1(Y)\le\frac{2+\sqrt{46}}{12}$ for every metric space $Y$.

\item In 1994, Kirchheim~\cite[pp.~119--120, Theorem~9 and the subsequent remark]{Kir} published his density theorem for metric spaces. In particular, if $E$ is countably $1$-rectifiable and $\HH^1(E)<\infty$, then its one-dimensional density is $1$ almost everywhere, as in~\eqref{eq:intro-density}.

\item In 1998, Schechter obtained the bound $\sigma_1(Y)<0.7266$ for arbitrary metric spaces $Y$ (see the 2002 doctoral thesis~\cite[p.~13, Figure~1.1]{Schechter}).
As De Lellis et al.~\cite[authors' manuscript, p.~4, footnote~2]{DL} observed, Schechter's precise upper bound is the unique positive root of $8s^3+4s^2-3s-3=0$, approximately $0.72655$.

\item In 2000, Farag~\cite[p.~127, Definition~4 and Theorem~34]{Farag00} showed that a purely $1$-unrectifiable set $E$ in a Hilbert space with $0<\HH^1(E)<\infty$ has lower $1$-density at most $\frac{1}{2}$ almost everywhere under a condition on its essential flatness.
In 2002 he gave a different proof in the plane under an additional flatness assumption~\cite[p.~20, Theorem~5]{Farag}.

\item In 2006, Metelichenko~\cite[p.~45, Theorem~2.15]{Met} proved that $\sigma_1(G)\le\frac{1}{2}$ if $G$ is a locally compact group equipped with an invariant metric for which $\HH^1$ is a Haar measure on $G$.

\item In 2024, De Lellis, Glaudo, Massaccesi and Vittone~\cite[authors' manuscript, Theorems~1.3, 3.3 and~4.3 and Remark~4.4]{DL} improved the planar upper bound to $\frac{7}{10}$ and gave another proof of Schechter's bound.

\item In 2025, Bate~\cite[v3, p.~2, Theorem~1.1 and (1.2)]{Bate} constructed a purely $1$-unrectifiable set $S\subseteq\ell^1$ such that $\HH^1(S\cap B_r(\mathbf{x}))=r$ for every $\mathbf{x}\in S$ and every $r>0$.

\item In September 2026, Lin~\cite{Lin} posted on GitHub a proof, formalized in Lean~4, that $\sigma_1(H)\le 0.6934$ for every real Hilbert space $H$. A separate manuscript of Lin~\cite{LinSix} gives the planar upper bound $0.6933064218\ldots$.

\item On December~27, 2026, OpenAI Codex and Cinna Davis~\cite{CD} reported the planar upper bound $0.685$ in a manuscript posted on GitHub. Their research log for the same day records an improvement to $0.6825$.
\end{itemize}

\Needspace{6\baselineskip}
\introheading{Main results}

\begin{theorem}\label{thm:main}
Let $H$ be a real or complex Hilbert space and let $E\subseteq H$ be a Borel set with $\HH^1(E)<\infty$.
If
\[
 \Theta_*^1(E,\mathbf{x})>\frac{1}{2}
 \quad\text{for $\HH^1$-almost every $\mathbf{x}\in E$,}
\]
then $E$ is countably $1$-rectifiable.
\end{theorem}

\Needspace{6\baselineskip}
The following corollary settles Besicovitch's $1/2$ conjecture in the plane~\cite[authors' manuscript, p.~2, Conjecture~1.1]{DL}.

\begin{corollary}\label{cor:plane}
Let $E\subseteq\R^2$ be a Borel set with $\HH^1(E)<\infty$.
If $\Theta_*^1(E,\mathbf{x})>\frac{1}{2}$ for $\HH^1$-almost every $\mathbf{x}\in E$, then $E$ is countably $1$-rectifiable.
\end{corollary}

Dickinson's example~\cite[pp.~371--373, Chapter~III, Theorems~1 and~2]{Dic} shows that the strict inequality in Corollary~\ref{cor:plane} cannot be replaced by $\Theta_*^1(E,\mathbf{x})\ge\frac{1}{2}$.

\introheading{Outline of the proof}

The proof rests on two incompatible estimates for the measure of $E$ outside a compact subset $K$.

\begin{itemize}[before={},label=\textbullet,leftmargin=1.5em,itemsep=5pt]
\item Suppose that $E$ is not countably $1$-rectifiable. Then $E$ contains a purely $1$-unrectifiable Borel set $P$ of positive measure.
Let $K\subseteq P$ be any compact set of positive measure that is doubling in the induced metric.
Consider a partition of $K$ into two nonempty compact sets
\[
 K=K^0\mathbin{\dot\cup}K^1
\]
and choose $\mathbf{a}\in K^0$ and $\mathbf{b}\in K^1$ such that
\[
 g\triangleq d(\mathbf{a},\mathbf{b})=\dist(K^0,K^1).
\]
Using locally flat Lipschitz functions and the doubling property of $K$, we show that for each $M\ge2$ there is a sequence of such partitions and corresponding pairs of points for which $g\to0$ and
\[
 \HH^1\bigl((E\setminus K)\cap B_{Mg}(\mathbf{a})\bigr)=o(g).
\]

\item The lower density hypothesis $\Theta_*^1(E,\mathbf{x})>\frac{1}{2}$ allows us to choose a compact doubling set $K\subseteq P$ of positive measure and constants $M\ge2$ and $c>0$ such that
\[
 \HH^1\bigl((E\setminus K)\cap B_{Mg}(\mathbf{a})\bigr)\ge cg
\]
for every such partition and every corresponding pair of points, provided $g$ is sufficiently small.
This gives the desired contradiction.

\item The main difficulty is to prove the lower bound~\eqref{eq:lower}.
Our earlier work on Gaussian measures in infinite-dimensional spaces suggested averaging the oscillation of a linear functional on a set (see~\eqref{eq:oscdef}) with respect to a Gaussian measure.
This leads to the Gaussian width of the set (Definition~\ref{def:width}).

Regard $H$ as a real Hilbert space.
For a nonempty finite set $F\subseteq H$, let $V\triangleq\operatorname{span}_{\R}F$ and let $\gamma_V$ denote the standard Gaussian measure on $V$.
We define the Gaussian width of $F$ by
\[
 W(F)\triangleq
 \sqrt{\frac{\pi}{2}}
 \int\limits_V
 \left(
 \max\limits_{\mathbf{x}\in F}
 \langle\mathbf{x},\mathbf{u}\rangle_H
 -
 \min\limits_{\mathbf{x}\in F}
 \langle\mathbf{x},\mathbf{u}\rangle_H
 \right)
 \dd\gamma_V(\mathbf{u}).
\]
For an arbitrary nonempty set $A\subseteq H$, put
\[
 W(A)\triangleq
 \sup\limits_{\substack{\varnothing\ne F\subseteq A\\\#F<\infty}}W(F).
\]
Thus Gaussian width measures the average extent of the one-dimensional projections of a set.
Our normalization gives
\[
 W(\{\mathbf{x},\mathbf{y}\})=\|\mathbf{x}-\mathbf{y}\|_H
\]
for every $\mathbf{x},\mathbf{y}\in H$, so the Gaussian width of a set is at least its diameter (see~\eqref{eq:two}).

An estimate for the oscillations of one-dimensional projections (Lemma~\ref{lem:osc}) allows us, under suitable hypotheses, to select several compact sets whose union has Gaussian width strictly less than the sum of their Gaussian widths.
We give a lower bound for the difference in~\eqref{eq:merge}.
Given an arbitrarily small $\delta>0$, we use this bound to minimize a functional over partitions of a finite index set (see~\eqref{eq:partition-functional}).
Each part determines a compact set, the union of the sets indexed by that part.
For one of these compact sets, say $B$, let $U$ be the union of the remaining sets.
We show that $B$ can be chosen so that, for every diametral pair $\mathbf{p},\mathbf{q}$ for $B$ (see the paragraph following~\eqref{eq:metric}), the sum of the distances from $\mathbf{p}$ and $\mathbf{q}$ to $U$ exceeds $(1-\delta)$ times the diameter of $B$ (see~\eqref{eq:ends}).

Finally, we take disjoint open balls centered at the two points of a diametral pair.
The lower density bound and the local upper bound for Hausdorff measure in~\eqref{eq:K0-lower} and~\eqref{eq:K0-upper} give the measure estimate~\eqref{eq:outside}, from which we deduce the required lower bound.
\end{itemize}

In Section~\ref{sec:prelim} we give the basic definitions, fix notation and prove a local estimate for measures of Hausdorff type.
In Section~\ref{sec:width} we define Gaussian width in Hilbert spaces, relate it to diameter and prove a result on partitions of finite covers by compact sets.
In Section~\ref{sec:partition} we bound the diameter of a purely $1$-unrectifiable compact set and use the doubling property to prove a partition lemma.
In Section~\ref{sec:density} we derive the lower bound for the measure from the lower density hypothesis in a Hilbert space and prove Theorem~\ref{thm:main}.
Section~\ref{sec:open} discusses the extent to which the theorem holds in Banach spaces and concludes with an open problem.

\section{Preliminaries}\label{sec:prelim}

We write $\N\triangleq\{1,2,\ldots\}$ and denote the sets of integers, rational numbers and real numbers by $\Z$, $\Q$ and $\R$, respectively.
For a set $A$, we denote its cardinality by $\#A$ and its indicator function by $\ind_A$. We write $\dot\cup$ for disjoint union. An empty sum is zero and an empty union is the empty set.

Let $(Y,d)$ be a metric space. For $\mathbf{x}\in Y$, $r\ge0$ and nonempty sets $A,B\subseteq Y$, we write
\begin{equation}\label{eq:metric}
 \begin{aligned}
 B_r(\mathbf{x})&\triangleq\{\mathbf{y}\in Y:d(\mathbf{x},\mathbf{y})<r\},&
 \overline B_r(\mathbf{x})&\triangleq\{\mathbf{y}\in Y:d(\mathbf{x},\mathbf{y})\le r\},\\
 D(A)&\triangleq\sup\limits_{\mathbf{y},\mathbf{z}\in A}d(\mathbf{y},\mathbf{z}),&
 \dist(A,B)&\triangleq\inf\limits_{\mathbf{y}\in A,\,\mathbf{z}\in B}d(\mathbf{y},\mathbf{z}).
 \end{aligned}
\end{equation}
We adopt the conventions
\[
 D(\varnothing)\triangleq0,\qquad
 \dist(\mathbf{x},B)\triangleq\dist(\{\mathbf{x}\},B).
\]
We denote the closure and the interior of $A$ in $Y$ by $\overline A$ and $\operatorname{int}_Y A$, respectively.
If $A$ is nonempty and compact, then $d$ attains its maximum on $A\times A$ by continuity. Thus there are points $\mathbf{p},\mathbf{q}\in A$ with $d(\mathbf{p},\mathbf{q})=D(A)$.
We call $\mathbf{p},\mathbf{q}$ a \emph{diametral pair} for $A$.
For $r>0$, we say that $A$ is \emph{$r$-separated} if any two distinct points of $A$ are at distance at least $r$.

An outer measure $\nu$ on a metric space $(Y,d)$ is called a \emph{metric outer measure} if
\[
 \nu(A\cup B)=\nu(A)+\nu(B)
\]
whenever $A,B\subseteq Y$ are nonempty and $\dist(A,B)>0$.

Let $\nu$ be a Borel measure on $Y$ and $F\subseteq Y$ a Borel set.
We denote by $\nu|_F$ the restriction of $\nu$ to $F$, defined for every Borel set $A\subseteq Y$ by
\[
 (\nu|_F)(A)=\nu(A\cap F).
\]
For $s>0$ and a nonempty set $A$, we write $N_s^Y(A)$ for the closed $s$-neighborhood of $A$ and $\supp\nu$ for the support of $\nu$. Thus
\begin{equation}\label{eq:nbhd}
 \begin{gathered}
 N_s^Y(A)\triangleq\{\mathbf{x}\in Y:\dist(\mathbf{x},A)\le s\},\\
 \supp\nu\triangleq\{\mathbf{x}\in Y:\nu(B_r(\mathbf{x}))>0\text{ for every }r>0\}.
 \end{gathered}
\end{equation}

The oscillation of a bounded real-valued function $f$ on a nonempty set $A$ is
\begin{equation}\label{eq:oscdef}
 \osc\limits_A f\triangleq\sup\limits_{\mathbf{x}\in A}f(\mathbf{x})-\inf\limits_{\mathbf{x}\in A}f(\mathbf{x}).
\end{equation}
If $(Z,\rho)$ is a metric space and $f\colon Y\to Z$ is Lipschitz, we denote by $\Lip(f)$ the least Lipschitz constant of $f$.

In a Hilbert space $H$ we denote the inner product and the norm by $\ip{\cdot}{\cdot}$ and $\hn{\cdot}$, respectively,
and set $d(\mathbf{x},\mathbf{y})\triangleq\hn{\mathbf{x}-\mathbf{y}}$. For $A\subseteq H$, we write $\operatorname{span} A$ for the linear span of $A$.

We denote Lebesgue measure on the real line by $\LL^1$.

\begin{definition}\label{def:hausdorff}
Let $(Y,d)$ be a metric space and $w$ a nonnegative set function on the bounded closed subsets of $Y$ with $w(\varnothing)=0$.
For $A\subseteq Y$ and $h>0$, let $\mathcal C_h^Y(A)$ denote the family of all sequences $\left(V_i\right)_{i\in\N}$ of closed subsets of $Y$ such that
\[
 A\subseteq\bigcup\limits_{i=1}^{\infty}V_i,\qquad
 D(V_i)<h\quad\text{for every }i\in\N.
\]
For $E\subseteq Y$ and $\mathbf{x}\in Y$, set
\begin{equation}\label{eq:H}
 \begin{gathered}
 \HH_{w,h}(A)\triangleq
 \inf\limits_{\left(V_i\right)_{i\in\N}\in\mathcal C_h^Y(A)}
 \sum\limits_{i=1}^{\infty} w(V_i),\qquad
 \HH_w(A)\triangleq\lim\limits_{h\downarrow0}\HH_{w,h}(A),\\
 \HH_d^1\triangleq\HH_D,\qquad
 \Theta_*^1(E,\mathbf{x})\triangleq\liminf\limits_{r\downarrow0}
       \frac{\HH_d^1(E\cap B_r(\mathbf{x}))}{2r}.
 \end{gathered}
\end{equation}
The covers are at most countable. We complete a finite cover to a sequence by adjoining empty sets and use the convention $\inf\limits\varnothing\triangleq+\infty$.
If we replace $D(V_i)<h$ by $D(V_i)\le h$ in the definition of $\mathcal C_h^Y(A)$, the resulting infimum lies between $\HH_{w,2h}(A)$ and $\HH_{w,h}(A)$, so $\HH_w$ is unchanged.
The measure $\HH_d^1$ is the \emph{one-dimensional Hausdorff measure} (see~\cite[p.~171, \S\,2.10.2(1)]{Fed}).
We call $\Theta_*^1(E,\mathbf{x})$ the \emph{lower $1$-density} of $E$ at $\mathbf{x}$. When the metric is clear, we write $\HH^1$ for $\HH_d^1$.
\end{definition}

\Needspace{6\baselineskip}
\begin{definition}\label{def:rect}
Let $(Y,d)$ be a metric space and $E\subseteq Y$. For $S\subseteq\R$, let $\Lip(S,Y)$ denote the set of all Lipschitz maps from $S$ to $Y$.
\begin{itemize}
  \item\label{it:def-rect} We say that $E$ is \emph{countably $1$-rectifiable} if there are sequences of sets $\left(S_i\right)_{i\in\N}$ and maps $\left(f_i\right)_{i\in\N}$ with $S_i\subseteq\R$ and $f_i\in\Lip(S_i,Y)$ for each $i\in\N$ such that
    \begin{equation}\label{eq:rect}
     \HH^1\left(E\setminus\bigcup\limits_{i=1}^{\infty}f_i(S_i)\right)=0.
    \end{equation}
  \item\label{it:def-pure} We say that $E$ is \emph{purely $1$-unrectifiable} if $\HH^1(E\cap f(S))=0$ for every $S\subseteq\R$ and every $f\in\Lip(S,Y)$.
\end{itemize}
\end{definition}

\begin{lemma}\label{lem:local}
Let $(Y,d)$ be a complete separable metric space and let $w$ be as in Definition~\ref{def:hausdorff}. Let $F\subseteq Y$ be a Borel set such that $\nu\triangleq\HH_w|_F$ is finite. Suppose that for some $C\ge1$ and every nonempty bounded closed set $V\subseteq Y$ we have
\[
 D(V)\le w(V)\le CD(V),\qquad
 \lim\limits_{s\downarrow0}w(N_s^Y(V))=w(V).
\]
Then for every $\xi,\varepsilon>0$ there exist an open set $O\subseteq Y$ with $\nu(O)<\varepsilon$ and a number $b>0$ such that every bounded closed set $V\subseteq Y$ with $D(V)<b$ and $V\cap(F\setminus O)\ne\varnothing$ satisfies
\begin{equation}\label{eq:local}
 \nu(V)\le(1+\xi)w(V).
\end{equation}
\end{lemma}
\begin{proof}
For arbitrary $A\subseteq Y$ we again write $\nu(A)\triangleq\HH_w(A\cap F)$. By the Carath\'eodory construction~\cite[pp.~169--170, \S\,2.10.1]{Fed},
$\HH_w$ is a metric outer measure, and hence so is $\nu$. Thus every Borel set is $\nu$-measurable, and the restriction of $\nu$ to the Borel sets agrees with the original measure.
Let $\mathcal V$ be the family of all bounded closed subsets of $Y$. By~\eqref{eq:H} and $D\le w\le CD$, for every $\mathbf{x}\in Y$ we have
\begin{equation}\label{eq:local-singleton}
 \nu(\{\mathbf{x}\})\le w(\{\mathbf{x}\})=0.
\end{equation}
Moreover, for $V\in\mathcal V$ we have $w(V)>0$ if and only if $D(V)>0$.
For $m\in\N$, set
\begin{gather*}
 \mathcal V_m\triangleq
 \left\{V\in\mathcal V:0<D(V)<\frac{1}{m},\ \nu(V)>(1+\xi)w(V)\right\},\\
 O_m\triangleq\bigcup\limits_{V\in\mathcal V_m}\operatorname{int}_Y V,\qquad
 Z\triangleq F\cap\bigcap\limits_{m=1}^{\infty}O_m .
\end{gather*}
If $Z=\varnothing$, then $\nu(Z)=0$. Suppose that $Z\ne\varnothing$. By $D\le w\le CD$ and~\eqref{eq:local-singleton},
\[
 \mathcal V\setminus\{V\in\mathcal V:\nu(V)=w(V)=0\}
 =\{V\in\mathcal V:D(V)>0\}.
\]
Every member of this family is closed and $\nu$-measurable.
Given $\mathbf{x}\in Z$ and $s>0$, choose $m\in\N$ with $\frac{1}{m}<s$. Since $\mathbf{x}\in O_m$, the definition of $\mathcal V_m$ gives a set $V\in\mathcal V_m$ such that
\[
 \mathbf{x}\in\operatorname{int}_Y V,\qquad
 0<D(V)<\frac{1}{m}<s,\qquad
 \frac{\nu(V)}{w(V)}>1+\xi.
\]
Thus for every $\mathbf{x}\in Z$ we have
\begin{equation}\label{eq:cover}
 \inf\limits_{s>0}\ \sup\limits_{\substack{\mathbf{x}\in V\in\mathcal V\\0<D(V)<s}}
 \frac{\nu(V)}{w(V)}\ge1+\xi>1+\frac{\xi}{2}.
\end{equation}
For $V\in\mathcal V$ with $D(V)>0$, set $\widetilde V\triangleq N_{2D(V)}^Y(V)$. By~\eqref{eq:nbhd} and the triangle inequality,
\[
 \bigcup\limits_{\substack{T\in\mathcal V,\ T\cap V\ne\varnothing\\ D(T)\le2D(V)}}T
  \subseteq\widetilde V,\qquad
 D(\widetilde V)\le D(V)+4D(V)=5D(V),\qquad w(\widetilde V)\le5Cw(V).
\]
In view of~\eqref{eq:cover}, we may now apply~\cite[authors' manuscript, pp.~3--6, Definitions~1 and~3, (2.5), (2.7) and Lemma~3.2]{LM} with
\[
 \mathcal S=\mathcal V,\quad \zeta=w,\quad \mu=\nu,\quad B=Z,\quad
 \tau=2,\quad c=5,\quad \eta=5C,\quad t=1+\frac{\xi}{2}.
\]
For every open set $U$ containing $Z$ we obtain
\[
 \left(1+\frac{\xi}{2}\right)\HH_w(Z)\le\nu(U).
\]
Since $Z\subseteq F$ is Borel, the outer regularity of finite Borel measures~\cite[p.~245, (4) in the proof of Proposition~8.1.12]{Cohn} gives
\[
 \left(1+\frac{\xi}{2}\right)\nu(Z)=\left(1+\frac{\xi}{2}\right)\HH_w(Z)
 \le\inf\limits_{\substack{U\supseteq Z\\U\text{ open}}}\nu(U)=\nu(Z)<\infty.
\]
It follows that $\nu(Z)=0$. In either case, since $O_{m+1}\subseteq O_m$ and $\nu(Y)<\infty$, we have
\[
 \lim\limits_{m\to\infty}\nu(O_m)
 =\nu\left(\bigcap\limits_{m=1}^{\infty}O_m\right)
 =\nu\left(F\cap\bigcap\limits_{m=1}^{\infty}O_m\right)=0.
\]
Fix $m\in\N$ such that $\nu(O_m)<\varepsilon$. If $V\in\mathcal V_m$, then
\[
 \lim\limits_{s\downarrow0}(1+\xi)w(N_s^Y(V))=(1+\xi)w(V)<\nu(V).
\]
Since $D(V)<\frac{1}{m}$, we may choose $s>0$ so small that
\begin{gather*}
 0<D(V)\le D(N_s^Y(V))\le D(V)+2s<\frac{1}{m},\\
 (1+\xi)w(N_s^Y(V))<\nu(V)\le\nu(N_s^Y(V)).
\end{gather*}
Hence $N_s^Y(V)\in\mathcal V_m$, and consequently
\[
 V\subseteq\bigcup\limits_{\mathbf{x}\in V}B_s(\mathbf{x})
 \subseteq\operatorname{int}_Y N_s^Y(V)\subseteq O_m,\qquad
 \bigcup\limits_{V\in\mathcal V_m}V=O_m.
\]
If a bounded closed set $V$ satisfies $D(V)<\frac{1}{m}$ and $V\cap(F\setminus O_m)\ne\varnothing$, then $V\notin\mathcal V_m$ and hence $\nu(V)\le(1+\xi)w(V)$. When $D(V)=0$, both sides vanish by~\eqref{eq:local-singleton}. Taking $O=O_m$ and $b=\frac{1}{m}$ gives~\eqref{eq:local}.
\end{proof}

\Needspace{6\baselineskip}
\begin{proposition}\label{prop:interval}
Let $Y$ be a Banach space and $E\subseteq Y$. Then the following assertions hold.
\begin{itemize}
  \item\label{it:interval-rect} The set $E$ is countably $1$-rectifiable if and only if there is a sequence $\left(g_i\right)_{i\in\N}$ in $\Lip([0,1],Y)$ such that
    \[
     \HH^1\left(E\setminus\bigcup\limits_{i=1}^{\infty}g_i([0,1])\right)=0.
    \]
  \item\label{it:interval-pure} The set $E$ is purely $1$-unrectifiable if and only if for every $g\in\Lip([0,1],Y)$ we have
    \[
     \HH^1\bigl(E\cap g([0,1])\bigr)=0.
    \]
\end{itemize}
\end{proposition}
\begin{proof}
Let $S\subseteq\R$ and $f\in\Lip(S,Y)$. For each $k\in\Z$, set $A_k\triangleq S\cap[k,k+1]$.
The space $Y$ is complete, and any two of its points can be joined by a line segment of length equal to their distance. Thus, if $A_k\ne\varnothing$, it follows from~\cite[p.~1847, last sentence of Lemma~3.1]{BHW} that $f|_{A_k}$ extends to a map $F_k\in\Lip([k,k+1],Y)$. If $A_k=\varnothing$, set $F_k\equiv\mathbf{0}$ on $[k,k+1]$.
Put $g_k(t)\triangleq F_k(k+t)$ for $t\in[0,1]$. Then $g_k\in\Lip([0,1],Y)$ and
\begin{equation}\label{eq:interval-cover}
 f(S)=\bigcup\limits_{k\in\Z}f(A_k)\subseteq\bigcup\limits_{k\in\Z}g_k([0,1]).
\end{equation}

\proofstep{it:interval-rect}
Sufficiency follows from $[0,1]\subseteq\R$ and Definition~\ref{def:rect}~\ref{it:def-rect}.
Conversely, if $E$ is countably $1$-rectifiable, choose sequences $\left(S_i\right)_{i\in\N}$ and $\left(f_i\right)_{i\in\N}$ satisfying~\eqref{eq:rect}.
Applying the preceding construction to each $f_i$ gives maps $g_{i,k}\in\Lip([0,1],Y)$. By~\eqref{eq:interval-cover},
\[
 \HH^1\left(E\setminus\bigcup\limits_{(i,k)\in\N\times\Z}g_{i,k}([0,1])\right)
 \le\HH^1\left(E\setminus\bigcup\limits_{i=1}^{\infty}f_i(S_i)\right)=0.
\]
Since $\N\times\Z$ is countable, this proves necessity.

\proofstep{it:interval-pure}
Necessity follows from $[0,1]\subseteq\R$ and Definition~\ref{def:rect}~\ref{it:def-pure}.
Conversely, suppose that $\HH^1(E\cap g([0,1]))=0$ for every $g\in\Lip([0,1],Y)$. For any $S\subseteq\R$ and $f\in\Lip(S,Y)$, it follows from~\eqref{eq:interval-cover} that
\[
 \HH^1(E\cap f(S))\le\sum\limits_{k\in\Z}\HH^1\bigl(E\cap g_k([0,1])\bigr)=0.
\]
Thus $E$ is purely $1$-unrectifiable by Definition~\ref{def:rect}~\ref{it:def-pure}, proving sufficiency.
\end{proof}

\section{Gaussian width and partitions of compact sets}\label{sec:width}

Throughout this section $H$ is a real Hilbert space. We write $\osc\limits_A f$ for the oscillation of $f$ on $A$, as in~\eqref{eq:oscdef}.

\begin{definition}\label{def:width}
For $\mathbf{u},\mathbf{x}\in H$, set $f_{\mathbf{u}}(\mathbf{x})\triangleq\ip{\mathbf{x}}{\mathbf{u}}$. Let $V\subseteq H$ be a finite-dimensional linear subspace. If $\dim V\ge1$, define the standard Gaussian measure on $V$ in the coordinates of any orthonormal basis by
\[
 \dd\gamma_V(\mathbf{u})\triangleq(2\pi)^{-\frac{\dim V}{2}}\exp\left(-\frac{\hn{\mathbf{u}}^2}{2}\right)\dd \mathbf{u}.
\]
If $\dim V=0$, set $\gamma_V(A)\triangleq\ind_A(\mathbf{0})$ for every $A\subseteq V$.
For a nonempty finite set $F\subseteq V$ and a nonempty set $B\subseteq H$, we define $W_V(F)$ and the \emph{Gaussian width} $W(B)$ of $B$, respectively, by
\begin{equation}\label{eq:width}
 \begin{gathered}
 W_V(F)\triangleq\sqrt{\frac{\pi}{2}}\int\limits_V\osc\limits_F f_{\mathbf{u}}\dd\gamma_V(\mathbf{u}),\\
 W(B)\triangleq\sup\limits_{\substack{\varnothing\ne F\subseteq B\\\#F<\infty}}
 W_{\operatorname{span}F}(F),\qquad W(\varnothing)\triangleq0.
 \end{gathered}
\end{equation}
\end{definition}

With this normalization, Sudakov's formula~\cite[Proposition~14, p.~42 of the Russian edition]{Sud} identifies $W_V(F)$ in~\eqref{eq:width} with the first intrinsic volume of the convex hull of $F$ for every nonempty finite set $F\subseteq V$.

\Needspace{6\baselineskip}
\begin{lemma}\label{lem:widthbasic}
Let $V\subseteq H$ be a finite-dimensional subspace. Then the following assertions hold.
\begin{itemize}
  \item\label{it:width-basis} The measure $\gamma_V$ is independent of the choice of orthonormal basis.
  \item\label{it:width-finite} For every nonempty finite set $F\subseteq V$,
    \begin{equation}\label{eq:finiteW}
     W(F)=W_V(F)<\infty.
    \end{equation}
  \item\label{it:width-monotone} If $A\subseteq B\subseteq H$, then $W(A)\le W(B)$.
  \item\label{it:width-moments} For every $\mathbf{v}\in V$ and $p\in\{1,2\}$,
    \begin{equation}\label{eq:moments}
     \int\limits_V|\ip{\mathbf{v}}{\mathbf{u}}|^p\dd\gamma_V(\mathbf{u})
     =\begin{cases}
     \sqrt{\frac{2}{\pi}}\,\hn{\mathbf{v}},&p=1,\\[3pt]
     \hn{\mathbf{v}}^2,&p=2.
     \end{cases}
    \end{equation}
  \item\label{it:width-two} For every nonempty set $B\subseteq H$ and all $\mathbf{x},\mathbf{y}\in B$,
    \begin{equation}\label{eq:two}
     W(\{\mathbf{x},\mathbf{y}\})=d(\mathbf{x},\mathbf{y}),\qquad
     D(B)\le W(B).
    \end{equation}
\end{itemize}
\end{lemma}
\begin{proof}
\proofstep{it:width-basis}
If $\dim V\ge1$, the change of coordinates between any two orthonormal bases is orthogonal and hence preserves both the norm and Lebesgue measure.
Thus $\gamma_V$ is independent of the choice of orthonormal basis. For $V=\{\mathbf{0}\}$ the assertion follows from the definition.

\proofstep{it:width-finite}
Since $F$ is finite, the map $\mathbf{u}\mapsto\osc\limits_F f_{\mathbf{u}}$ is continuous. The Cauchy--Schwarz inequality gives
\[
 0\le\osc\limits_F f_{\mathbf{u}}\le D(F)\hn{\mathbf{u}},\qquad
 W_V(F)\le\sqrt{\frac{\pi}{2}}D(F)\int\limits_V\hn{\mathbf{u}}\dd\gamma_V(\mathbf{u})<\infty.
\]
Let $U\triangleq\operatorname{span}F$ and $U'\triangleq V\cap U^\perp$. By the definition of $\gamma_V$, the orthogonal decomposition $V=U\oplus U'$ gives
$\gamma_V=\gamma_U\otimes\gamma_{U'}$. For all $\mathbf{u}\in U$ and $\mathbf{v}\in U'$ we have
$f_{\mathbf{u}+\mathbf{v}}|_F=f_{\mathbf{u}}|_F$, whence
\[
 \int\limits_V\osc\limits_F f_{\mathbf{w}}\dd\gamma_V(\mathbf{w})
 =\int\limits_U\int\limits_{U'}\osc\limits_F f_{\mathbf{u}+\mathbf{v}}
       \dd\gamma_{U'}(\mathbf{v})\dd\gamma_U(\mathbf{u})
 =\int\limits_U\osc\limits_F f_{\mathbf{u}}\dd\gamma_U(\mathbf{u}).
\]
Thus $W_V(F)=W_U(F)$. For $\varnothing\ne F'\subseteq F$, this identity and the monotonicity of oscillation give
\[
 W_{\operatorname{span}F'}(F')=W_V(F')\le W_V(F)=W_{\operatorname{span}F}(F).
\]
Taking the supremum over all such $F'$ and noting that we may take $F'=F$, we obtain~\eqref{eq:finiteW}.

\proofstep{it:width-monotone}
For $A\subseteq B$, the inequality $W(A)\le W(B)$ follows directly from the supremum in~\eqref{eq:width}.

\proofstep{it:width-moments}
If $\mathbf{v}=\mathbf{0}$, both sides of~\eqref{eq:moments} vanish.
If $\mathbf{v}\ne\mathbf{0}$, we take $\frac{\mathbf{v}}{\hn{\mathbf{v}}}$ as the first basis vector and integrate out the remaining coordinates to obtain
\[
 \int\limits_V|\ip{\mathbf{v}}{\mathbf{u}}|^p\dd\gamma_V(\mathbf{u})
 =\frac{2\hn{\mathbf{v}}^p}{\sqrt{2\pi}}\int\limits_0^\infty t^p e^{-\frac{t^2}{2}}\dd t.
\]
Since
\[
 \int\limits_0^\infty t e^{-\frac{t^2}{2}}\dd t=1,\qquad
 \int\limits_0^\infty t^2 e^{-\frac{t^2}{2}}\dd t
 =\int\limits_0^\infty e^{-\frac{t^2}{2}}\dd t=\sqrt{\frac{\pi}{2}},
\]
this proves~\eqref{eq:moments}.

\proofstep{it:width-two}
Fix $\mathbf{x},\mathbf{y}\in B$ and let $V=\operatorname{span}\{\mathbf{x},\mathbf{y}\}$. By~\eqref{eq:finiteW} and the case $p=1$ of~\eqref{eq:moments},
\[
 W(\{\mathbf{x},\mathbf{y}\})=\sqrt{\frac{\pi}{2}}\int\limits_V
 |\ip{\mathbf{x}-\mathbf{y}}{\mathbf{u}}|\dd\gamma_V(\mathbf{u})
 =\hn{\mathbf{x}-\mathbf{y}}.
\]
Taking the supremum over $\mathbf{x},\mathbf{y}\in B$ and using the monotonicity of $W$, we obtain
\[
 D(B)=\sup\limits_{\mathbf{x},\mathbf{y}\in B}W(\{\mathbf{x},\mathbf{y}\})\le W(B).\qedhere
\]
\end{proof}

\begin{lemma}\label{lem:widthnet}
Let $H$ be a real Hilbert space and $K_0\subseteq H$ a compact set. Suppose that for every $r>0$ and every nonempty finite $r$-separated set $U$ in $K_0$ we have
\begin{equation}\label{eq:pack}
 \#U\le2+\frac{2D(U)}{r}.
\end{equation}
Then the following estimates hold for every nonempty closed set $V\subseteq K_0$.
\begin{itemize}
  \item\label{it:net-width} The Gaussian width of $V$ satisfies
    \[
     D(V)\le W(V)\le8\sqrt{\pi}\,D(V).
    \]
  \item\label{it:net-neighborhood} For every $0<s\le D(K_0)$,
    \begin{equation}\label{eq:Wcont}
     0\le W(N_s^{K_0}(V))-W(V)\le8\sqrt{\pi D(K_0)s}.
    \end{equation}
\end{itemize}
\end{lemma}
\begin{proof}
Let $A\subseteq K_0$ be a nonempty compact set and $T\subseteq K_0$ a nonempty finite set. Suppose that $0<s\le R$,
$D(T)\le R$ and $T\subseteq N_s^{K_0}(A)$. Assume first that $W(A)<\infty$.
For each $k\in\N$, choose $T_k$ of maximum cardinality among the $4^{-k}s$-separated subsets of $T$.
The maximality of $T_k$, together with~\eqref{eq:pack} and $4^{-k}s\le R$, gives
\begin{equation}\label{eq:net-size}
 \max\limits_{\mathbf{x}\in T}\dist(\mathbf{x},T_k)<4^{-k}s,\qquad
 1\le\#T_k\le2+\frac{2D(T_k)}{4^{-k}s}\le2+\frac{2R}{4^{-k}s}\le\frac{4R}{4^{-k}s}.
\end{equation}
Choose $m\in\N$ such that
\[
 4^{-m}s<\inf\limits_{\substack{\mathbf{x},\mathbf{y}\in T\\\mathbf{x}\ne\mathbf{y}}}d(\mathbf{x},\mathbf{y}),
\]
with the convention of Definition~\ref{def:hausdorff} for the infimum of the empty set.
Then $T_m=T$.

Since $A$ is compact and $T_1\subseteq N_s^{K_0}(A)$, we can choose a map $\mathbf{p}_1\colon T_1\to A$ such that for every $\mathbf{x}\in T_1$,
\begin{equation}\label{eq:net-start}
 d(\mathbf{x},\mathbf{p}_1(\mathbf{x}))=\min\limits_{\mathbf{y}\in A}d(\mathbf{x},\mathbf{y})\le s.
\end{equation}
Set $T_0\triangleq\mathbf{p}_1(T_1)$. For $2\le k\le m$, the set $T_{k-1}$ is finite and nonempty. We may therefore choose a map $\mathbf{p}_k\colon T_k\to T_{k-1}$ such that $\mathbf{p}_k(\mathbf{x})$ is a nearest point to $\mathbf{x}$ in $T_{k-1}$. By~\eqref{eq:net-size}, for every $\mathbf{x}\in T_k$,
\begin{equation}\label{eq:net-step}
 d(\mathbf{x},\mathbf{p}_k(\mathbf{x}))=\min\limits_{\mathbf{y}\in T_{k-1}}d(\mathbf{x},\mathbf{y})
 \le\max\limits_{\mathbf{z}\in T}\dist(\mathbf{z},T_{k-1})<4^{1-k}s.
\end{equation}

Fix $1\le k\le m$ and let
\[
 V\triangleq\operatorname{span}(T_k\cup T_{k-1}).
\]
For $\mathbf{x}\in T_k$ and $\mathbf{u}\in V$, put
\[
 a_{\mathbf{x}}(\mathbf{u})\triangleq f_{\mathbf{u}}(\mathbf{x}-\mathbf{p}_k(\mathbf{x}))=\ip{\mathbf{x}-\mathbf{p}_k(\mathbf{x})}{\mathbf{u}}.
\]
For $\mathbf{x},\mathbf{y}\in T_k$ with $\mathbf{x}\ne\mathbf{y}$ we have
\[
 |a_{\mathbf{x}}(\mathbf{u})-a_{\mathbf{y}}(\mathbf{u})|^2
 \le2\bigl(|a_{\mathbf{x}}(\mathbf{u})|^2+|a_{\mathbf{y}}(\mathbf{u})|^2\bigr)
 \le2\sum\limits_{\mathbf{z}\in T_k}|a_{\mathbf{z}}(\mathbf{u})|^2.
\]
If $\mathbf{x}=\mathbf{y}$, the left-hand side vanishes. By the definition of $a_{\mathbf{x}}$ and the fact that $\mathbf{p}_k(\mathbf{x})\in T_{k-1}$,
\begin{align*}
 \osc\limits_{T_k}f_{\mathbf{u}}
 &=\max\limits_{\mathbf{x},\mathbf{y}\in T_k}
 \bigl(f_{\mathbf{u}}(\mathbf{p}_k(\mathbf{x}))-f_{\mathbf{u}}(\mathbf{p}_k(\mathbf{y}))+a_{\mathbf{x}}(\mathbf{u})-a_{\mathbf{y}}(\mathbf{u})\bigr)\\
 &\le\osc\limits_{T_{k-1}}f_{\mathbf{u}}+\max\limits_{\mathbf{x},\mathbf{y}\in T_k}|a_{\mathbf{x}}(\mathbf{u})-a_{\mathbf{y}}(\mathbf{u})|\\
 &\le\osc\limits_{T_{k-1}}f_{\mathbf{u}}+\left(2\sum\limits_{\mathbf{x}\in T_k}|a_{\mathbf{x}}(\mathbf{u})|^2\right)^{\frac{1}{2}}.
\end{align*}
Integrating with respect to $\gamma_V$ and using~\eqref{eq:width}, identities~\eqref{eq:finiteW} and~\eqref{eq:moments} of Lemma~\ref{lem:widthbasic}, and the Cauchy--Schwarz inequality, we obtain
\begin{align*}
 &W(T_k)-W(T_{k-1})
 \le\sqrt{\pi}\int\limits_V\left(\sum\limits_{\mathbf{x}\in T_k}|a_{\mathbf{x}}(\mathbf{u})|^2\right)^{\frac{1}{2}}\dd\gamma_V(\mathbf{u})\\
 &\quad\le\left(\pi\sum\limits_{\mathbf{x}\in T_k}\int\limits_V|a_{\mathbf{x}}(\mathbf{u})|^2\dd\gamma_V(\mathbf{u})\right)^{\frac{1}{2}}=\left(\pi\sum\limits_{\mathbf{x}\in T_k}d(\mathbf{x},\mathbf{p}_k(\mathbf{x}))^2\right)^{\frac{1}{2}}\\
 &\quad\le\sqrt{\pi\#T_k}\,4^{1-k}s
 \le\sqrt{\frac{4\pi R}{4^{-k}s}}\,4^{1-k}s=4\cdot2^{1-k}\sqrt{\pi Rs}.
\end{align*}
Here we used~\eqref{eq:net-start} and~\eqref{eq:net-step} to bound $d(\mathbf{x},\mathbf{p}_k(\mathbf{x}))$ and~\eqref{eq:net-size} to bound $\#T_k$. Since $T_0\subseteq A$ and $T_m=T$, it follows that
\begin{align*}
 W(T)-W(A)&\le W(T_m)-W(T_0)
 =\sum\limits_{k=1}^m\bigl(W(T_k)-W(T_{k-1})\bigr)\\
 &\le4\sqrt{\pi Rs}\sum\limits_{k=1}^m 2^{1-k}
 =8(1-2^{-m})\sqrt{\pi Rs}\le8\sqrt{\pi Rs}.
\end{align*}
If $W(A)=\infty$, then $W(T)<\infty=W(A)$. Thus in either case
\begin{equation}\label{eq:near}
 W(T)\le W(A)+8\sqrt{\pi Rs}.
\end{equation}

\proofstep{it:net-width}
Let $V\subseteq K_0$ be nonempty and closed. If $D(V)>0$, choose $\mathbf{x}\in V$. Then $V\subseteq N_{D(V)}^{K_0}(\{\mathbf{x}\})$.
For every nonempty finite set $T\subseteq V$ we may therefore apply~\eqref{eq:near} with $A=\{\mathbf{x}\}$ and $R=s=D(V)$.
Together with~\eqref{eq:two}, \eqref{eq:width} and~\eqref{eq:finiteW}, this gives
\[
 D(V)\le W(V)=\sup\limits_{\substack{\varnothing\ne T\subseteq V\\\#T<\infty}}W(T)
 \le W(\{\mathbf{x}\})+8\sqrt{\pi}\,D(V)=8\sqrt{\pi}\,D(V).
\]
If $D(V)=0$, then $V$ is a singleton and $W(V)=0$.

\proofstep{it:net-neighborhood}
Let $0<s\le D(K_0)$. Every nonempty finite set $T\subseteq N_s^{K_0}(V)$ satisfies $D(T)\le D(K_0)$.
Apply~\eqref{eq:near} with $A=V$ and $R=D(K_0)$. Since $V\subseteq N_s^{K_0}(V)$ and $W(V)<\infty$ by part~\ref{it:net-width}, it follows from~\eqref{eq:width} and~\eqref{eq:finiteW} that
\[
 0\le W(N_s^{K_0}(V))-W(V)
 =\sup\limits_{\substack{\varnothing\ne T\subseteq N_s^{K_0}(V)\\\#T<\infty}}
 \bigl(W(T)-W(V)\bigr)\le8\sqrt{\pi D(K_0)s}.\qedhere
\]
\end{proof}

\Needspace{6\baselineskip}
Let $n\in\N$ and let $A_0,\ldots,A_n$ be nonempty sets, which need not be disjoint. For each $1\le i\le n$, choose
\begin{equation}\label{eq:data}
 \alpha_i,\beta_i\in\{0,\ldots,n\}\setminus\{i\},\qquad
 \mathbf{p}_i,\mathbf{q}_i\in A_i,\qquad \mathbf{p}'_i\in A_{\alpha_i},\qquad \mathbf{q}'_i\in A_{\beta_i}.
\end{equation}
Fix $1\le i\le n$ and a real-valued function $f$ whose domain contains $\mathbf{p}_i,\mathbf{q}_i,\mathbf{p}'_i,\mathbf{q}'_i$.
For such $i$ and $f$ and for any nonempty set $T\subseteq\{1,\ldots,n\}$, write
\begin{equation}\label{eq:pointcost}
 E_i(f)\triangleq|f(\mathbf{p}_i)-f(\mathbf{p}'_i)|+|f(\mathbf{q}_i)-f(\mathbf{q}'_i)|,
 \qquad B(T)\triangleq\left(\bigcup\limits_{i\in T}\{\alpha_i,\beta_i\}\right)\setminus T.
\end{equation}

\Needspace{6\baselineskip}
\begin{lemma}\label{lem:osc}
There exist a nonempty set $S\subseteq\{1,\ldots,n\}$ and an index $z\in\{0,\ldots,n\}\setminus S$, both depending only on $\left(\alpha_i,\beta_i\right)_{i\in\{1,\ldots,n\}}$. Set
\[
 I\triangleq S\cup\{z\},\qquad A\triangleq\bigcup\limits_{i\in I}A_i.
\]
Then the following assertions hold.
\begin{itemize}
  \item\label{it:osc-indices} For every $i\in S$ we have $\alpha_i,\beta_i\in I$.
  \item\label{it:osc-bound} For every bounded real-valued function $f$ on $A$ we have
    \begin{equation}\label{eq:osc}
     2\left(\sum\limits_{i\in I}\osc\limits_{A_i} f-\osc\limits_A f\right)
     \ge\sum\limits_{i\in S}\bigl(|f(\mathbf{p}_i)-f(\mathbf{q}_i)|-E_i(f)\bigr).
    \end{equation}
\end{itemize}
\end{lemma}
\begin{proof}
\proofstep{it:osc-indices}
By~\eqref{eq:pointcost}, $B(\{1,\ldots,n\})\subseteq\{0\}$. Hence there exists a nonempty set $S\subseteq\{1,\ldots,n\}$ such that
\[
 \#S=\min\limits_{\substack{\varnothing\ne T\subseteq\{1,\ldots,n\}\\\#B(T)\le1}}\#T,
 \qquad \#B(S)\le1.
\]
Among all such sets $S$, choose the one whose elements, listed in increasing order, form the lexicographically least sequence. Set
\[
 z\triangleq\min\limits\{j\in\{0,\ldots,n\}\setminus S:B(S)\subseteq\{j\}\}.
\]
Such a $z$ exists since $\#B(S)\le1$ and $0\notin S$. Thus $S$ and $z$ depend only on $\left(\alpha_i,\beta_i\right)_{i\in\{1,\ldots,n\}}$,
and $\alpha_i,\beta_i\in I$ for every $i\in S$.

\proofstep{it:osc-bound}
The minimality of $S$ also gives
\begin{equation}\label{eq:out}
 \forall\,\varnothing\ne T\subsetneq S,\quad\#B(T)\ge2,\qquad
 \sum\limits_{i\in S}\bigl(\ind_{\{z\}}(\alpha_i)+\ind_{\{z\}}(\beta_i)\bigr)\ge2.
\end{equation}
Indeed, if $\varnothing\ne T\subsetneq S$, then $\#B(T)\le1$ would imply $\#S\le\#T<\#S$. Thus $\#B(T)\ge2$.
If $S$ has just one element $i$, then $\alpha_i=\beta_i=z$. If $\#S\ge2$, put
\[
 T_z\triangleq\{i\in S:z\in\{\alpha_i,\beta_i\}\}.
\]
For any $k\in S$ we have $\varnothing\ne S\setminus\{k\}\subsetneq S$, so
\[
 B(S\setminus\{k\})\subseteq\{k,z\},\qquad \#B(S\setminus\{k\})\ge2.
\]
Hence $B(S\setminus\{k\})=\{k,z\}$ and consequently $T_z\setminus\{k\}\ne\varnothing$. Since $k$ was arbitrary,
\[
 \sum\limits_{i\in S}(\ind_{\{z\}}(\alpha_i)+\ind_{\{z\}}(\beta_i))
 \ge\#T_z\ge2.
\]
This proves~\eqref{eq:out}.

If $f$ is constant, both sides of~\eqref{eq:osc} vanish.
Now let $h\colon A\to\{0,1\}$ be surjective. Choose $\mathbf{a}\in A_z$ and set $g(\mathbf{x})\triangleq|h(\mathbf{x})-h(\mathbf{a})|$ for every $\mathbf{x}\in A$.
Since either $g=h$ or $g=1-h$, we have, for all $\mathbf{x},\mathbf{y}\in A$,
\[
 g(\mathbf{a})=0,\qquad
 |g(\mathbf{x})-g(\mathbf{y})|=|h(\mathbf{x})-h(\mathbf{y})|.
\]
Thus~\eqref{eq:osc} holds for $h$ if and only if it holds for $g$. Put
\[
 M\triangleq\{i\in I:\osc\limits_{A_i}g=1\},\qquad
 b\triangleq\sum\limits_{i\in S}|g(\mathbf{p}_i)-g(\mathbf{q}_i)|,\qquad
 e\triangleq\sum\limits_{i\in S}E_i(g).
\]
Since
\[
 \osc\limits_A g=1,\qquad \sum\limits_{i\in I}\osc\limits_{A_i}g=\#M,
\]
inequality~\eqref{eq:osc} for $f=g$ is equivalent to $2\#M-b+e\ge2$.
As $\mathbf{p}_i,\mathbf{q}_i\in A_i$ for every $i\in S$, we have
\begin{equation}\label{eq:osc-count}
 0\le b\le\sum\limits_{i\in S}\osc\limits_{A_i}g=\#M-\osc\limits_{A_z}g,\quad
 2\#M-b+e=\#M+(\#M-b)+e\ge \#M+e.
\end{equation}
Since $\#M,b,e\in\Z$ and $e\ge0$, we obtain
\[
 2\#M-b+e\ge
 \begin{cases}
 \#M+e\ge2,&\#M\ge2,\\
 2+e\ge2,&\#M=1,\ b=0.
 \end{cases}
\]
It remains to consider the case $\#M=b\in\{0,1\}$. By~\eqref{eq:osc-count},
\[
 0\le\osc\limits_{A_z}g\le\#M-b=0.
\]
Since $\mathbf{a}\in A_z$ and $g(\mathbf{a})=0$, we have $g|_{A_z}=0$. Put
\[
 T\triangleq\{i\in S:g|_{A_i}=1\}.
\]
If $\varnothing\ne T\subsetneq S$, then every $j\in B(T)\setminus M$ belongs to $I\setminus(T\cup M)$.
By the definitions of $T$ and $M$ and the fact that $g|_{A_z}=0$, we have $g|_{A_j}=0$ for each such $j$.
On the other hand, $g(\mathbf{p}_i)=g(\mathbf{q}_i)=1$ whenever $i\in T$. Hence
\begin{align*}
 e&\ge\sum\limits_{i\in T}
 \bigl(\ind_{B(T)\setminus M}(\alpha_i)+\ind_{B(T)\setminus M}(\beta_i)\bigr)\\
 &=\sum\limits_{j\in B(T)\setminus M}\sum\limits_{i\in T}
 \bigl(\ind_{\{j\}}(\alpha_i)+\ind_{\{j\}}(\beta_i)\bigr)
 \ge\#(B(T)\setminus M).
\end{align*}
Together with~\eqref{eq:out}, this gives
\[
 2\#M-b+e=\#M+e\ge\#(B(T)\cap M)+\#(B(T)\setminus M)=\#B(T)\ge2.
\]
If $T=S$, then $g|_{A_z}=0$ and~\eqref{eq:out} give
\[
 2\#M-b+e\ge e=\sum\limits_{i\in S}
 \bigl(\ind_{\{z\}}(\alpha_i)+\ind_{\{z\}}(\beta_i)\bigr)\ge2.
\]
Finally, suppose that $T=\varnothing$. If $\#M=0$, then $g|_{A_i}=0$ for all $i\in I$, whence $\osc\limits_A g=0$, a contradiction. Hence $b=\#M=1$, and there is a unique $k\in S$ such that
\[
 |g(\mathbf{p}_k)-g(\mathbf{q}_k)|=1,\qquad M=\{k\},\qquad
 \forall\,j\in I\setminus\{k\},\quad g|_{A_j}=0.
\]
Since $\alpha_k,\beta_k\in I\setminus\{k\}$, we have
\[
 g(\mathbf{p}'_k)=g(\mathbf{q}'_k)=0,\qquad
 e\ge E_k(g)=g(\mathbf{p}_k)+g(\mathbf{q}_k)=1.
\]
As $b=\#M=1$, this yields $2\#M-b+e\ge2$. We have now proved~\eqref{eq:osc} for every $\{0,1\}$-valued function.

Let $f$ be a bounded real-valued function on $A$. For $t\in\R$ and any nonempty set $B\subseteq A$, put
\[
 g_t\triangleq\ind_{\{\mathbf{x}\in A:f(\mathbf{x})>t\}},\qquad
 m_B\triangleq\inf\limits_B f,\qquad M_B\triangleq\sup\limits_B f.
\]
If $m_B<t<M_B$, there exist $\mathbf{x},\mathbf{y}\in B$ such that $f(\mathbf{x})<t<f(\mathbf{y})$. If $t<m_B$ or $t\ge M_B$, then $g_t$ is constant on $B$. Thus
\[
 \ind_{(m_B,M_B)}(t)\le\osc\limits_B g_t\le\ind_{[m_B,M_B)}(t).
\]
More precisely, the definition of $g_t$ gives
\[
\osc\limits_B g_t=
\begin{cases}
	\ind_{[m_B,M_B)}(t), & m_B\in f(B),\\
	\ind_{(m_B,M_B)}(t), & m_B\notin f(B).
\end{cases}
\]
It follows that $t\mapsto\osc\limits_B g_t$ is Borel measurable
and that its Lebesgue integral over $\R$ is $M_B-m_B$. Applying this observation also to the two-point set $\{\mathbf{x},\mathbf{y}\}\subseteq A$, we obtain
\begin{equation}\label{eq:levels}
 \int\limits_\R\osc\limits_B g_t\dd t=\osc\limits_B f,\qquad
 \int\limits_\R|g_t(\mathbf{x})-g_t(\mathbf{y})|\dd t=|f(\mathbf{x})-f(\mathbf{y})|.
\end{equation}
Since the choice of $S$ and $z$ is independent of $t$, inequality~\eqref{eq:osc} holds for every $g_t$ with the same index sets $S$ and $I$.
Integrating with respect to $t$ and using~\eqref{eq:levels}, we obtain
\begin{align*}
 &2\left(\sum\limits_{i\in I}\osc\limits_{A_i}f-\osc\limits_A f\right)
 =\int\limits_\R 2\left(\sum\limits_{i\in I}\osc\limits_{A_i}g_t-\osc\limits_A g_t\right)\dd t\\
 &\quad\ge\sum\limits_{i\in S}\int\limits_\R
 \bigl(|g_t(\mathbf{p}_i)-g_t(\mathbf{q}_i)|-E_i(g_t)\bigr)\dd t
 =\sum\limits_{i\in S}\bigl(|f(\mathbf{p}_i)-f(\mathbf{q}_i)|-E_i(f)\bigr).\qedhere
\end{align*}
\end{proof}

\Needspace{6\baselineskip}
\begin{proposition}\label{prop:merge}
Fix $n\in\N$ and $0<\delta<1$. Let $A_0,\ldots,A_n\subseteq H$ be compact sets of positive diameter and finite Gaussian width.
For each $1\le i\le n$, put
\[
 U_i\triangleq\bigcup\limits_{\substack{0\le k\le n\\k\ne i}}A_k.
\]
Suppose that for each $1\le i\le n$ there is a diametral pair $\mathbf{p}_i,\mathbf{q}_i$ for $A_i$ satisfying
\begin{equation}\label{eq:close}
 \dist(\mathbf{p}_i,U_i)+\dist(\mathbf{q}_i,U_i)\le(1-\delta)D(A_i).
\end{equation}
Then there exist a nonempty set $S\subseteq\{1,\ldots,n\}$ and an index $z\in\{0,\ldots,n\}\setminus S$ such that, with $I=S\cup\{z\}$,
\begin{equation}\label{eq:merge}
 \sum\limits_{i\in I}W(A_i)-W\left(\bigcup\limits_{i\in I}A_i\right)
 \ge\frac{\delta}{2}\sum\limits_{i\in S}D(A_i)>0.
\end{equation}
\end{proposition}
\begin{proof}
For each $1\le i\le n$, the compactness of $U_i$ allows us to choose indices $\alpha_i,\beta_i$ and points $\mathbf{p}'_i,\mathbf{q}'_i$ as in~\eqref{eq:data} so that
\begin{equation}\label{eq:nearest}
 d(\mathbf{p}_i,\mathbf{p}'_i)=\dist(\mathbf{p}_i,U_i),\qquad
 d(\mathbf{q}_i,\mathbf{q}'_i)=\dist(\mathbf{q}_i,U_i).
\end{equation}
Let $S$, $z$ and $I$ be as in Lemma~\ref{lem:osc}.
Choose $\mathbf{x}_i\in A_i$ for $0\le i\le n$. Fix a nonempty finite set
$
 T\subseteq\bigcup\limits_{i\in I}A_i.
$

For $0\le i\le n$, put
\[
 F_i\triangleq A_i\cap\left(T\cup\{\mathbf{x}_i\}\cup\bigcup\limits_{k=1}^n\{\mathbf{p}_k,\mathbf{q}_k,\mathbf{p}'_k,\mathbf{q}'_k\}\right),
 \quad
 F\triangleq\bigcup\limits_{i\in I} F_i.
\]
By~\eqref{eq:data} and the choice of $T$, we have, for each $1\le i\le n$,
\[
 T\subseteq F,\qquad
 \mathbf{p}_i,\mathbf{q}_i\in F_i,\quad \mathbf{p}'_i\in F_{\alpha_i},\quad \mathbf{q}'_i\in F_{\beta_i}.
\]
Since $S$ and $z$ depend only on $\left(\alpha_i,\beta_i\right)_{i\in\{1,\ldots,n\}}$, applying Lemma~\ref{lem:osc} to $\left(F_i\right)_{i\in\{0,\ldots,n\}}$ gives the same $S$ and $z$.

Set $V\triangleq\operatorname{span} F$. Since $\alpha_i,\beta_i\in I$ for $i\in S$,
we may apply~\eqref{eq:osc} to $f_{\mathbf{u}}|_F$ for every $\mathbf{u}\in V$.
Recall from~\eqref{eq:pointcost} that for each $i\in S$,
\[
 E_i(f_{\mathbf{u}})=|\ip{\mathbf{p}_i-\mathbf{p}'_i}{\mathbf{u}}|+|\ip{\mathbf{q}_i-\mathbf{q}'_i}{\mathbf{u}}|.
\]
By the monotonicity of $W$, we have $W(T)\le W(F)$ and $W(F_i)\le W(A_i)$ for every $i\in I$.
Moreover, $d(\mathbf{p}_i,\mathbf{q}_i)=D(A_i)$ for all $i\in S$. Integrating~\eqref{eq:osc} with respect to $\gamma_V$ and using~\eqref{eq:width}, \eqref{eq:finiteW} and~\eqref{eq:two}, we obtain
\begin{align*}
 &2\left(\sum\limits_{i\in I}W(A_i)-W(T)\right)
 \ge 2\left(\sum\limits_{i\in I}W(F_i)-W(F)\right)\\
 &\quad=\sqrt{2\pi}\int\limits_V\left(\sum\limits_{i\in I}\osc\limits_{F_i}f_{\mathbf{u}}-\osc\limits_F f_{\mathbf{u}}\right)\dd\gamma_V(\mathbf{u})\\
 &\quad\ge\sqrt{\frac{\pi}{2}}\sum\limits_{i\in S}\int\limits_V
 \bigl(|f_{\mathbf{u}}(\mathbf{p}_i)-f_{\mathbf{u}}(\mathbf{q}_i)|-E_i(f_{\mathbf{u}})\bigr)\dd\gamma_V(\mathbf{u})\\
 &\quad=\sum\limits_{i\in S}\bigl(D(A_i)-d(\mathbf{p}_i,\mathbf{p}'_i)-d(\mathbf{q}_i,\mathbf{q}'_i)\bigr)\ge\delta\sum\limits_{i\in S}D(A_i),
\end{align*}
where the last inequality follows from~\eqref{eq:nearest} and~\eqref{eq:close}. Thus
\[
 W(T)\le\sum\limits_{i\in I}W(A_i)-\frac{\delta}{2}\sum\limits_{i\in S}D(A_i).
\]
Since $S$ and $z$ are independent of $T$, taking the supremum over all such $T$ and using~\eqref{eq:width} and~\eqref{eq:finiteW} gives~\eqref{eq:merge}.
\end{proof}

\Needspace{6\baselineskip}
\begin{proposition}\label{prop:cost}
Let $n\in\N$ and let $A_0,\ldots,A_n\subseteq H$ be compact sets of positive diameter such that
\[
 A_0\subseteq X=\bigcup\limits_{i=1}^n A_i.
\]
Let $\nu$ be a finite Borel measure on $X$ and suppose that for some $C\ge1$ and every nonempty compact set $F\subseteq X$ we have
\[
 \nu(F)\le W(F)\le CD(F).
\]
Given $0<\delta<1$, put
\begin{equation}\label{eq:budget}
 q\triangleq\max\limits_{1\le i\le n}W(A_i)
 +\frac{2C}{\delta}\left(\sum\limits_{i=1}^nW(A_i)-\nu(X)\right).
\end{equation}
If
\[
 q+\left(1+\frac{2C}{\delta}\right)W(A_0)<W(X),
\]
then there exists a nonempty set $J\subseteq\{1,\ldots,n\}$ such that the sets
\begin{equation}\label{eq:other}
 B_J\triangleq\bigcup\limits_{i\in J}A_i,\qquad
 U_J\triangleq\bigcup\limits_{i\in\{0,\ldots,n\}\setminus J}A_i
\end{equation}
satisfy the following conditions.
\begin{itemize}
  \item\label{it:cost-width} $W(B_J)\le q$.
  \item\label{it:cost-ends} Every diametral pair $\mathbf{p},\mathbf{q}$ for $B_J$ satisfies
    \begin{equation}\label{eq:ends}
     \dist(\mathbf{p},U_J)+\dist(\mathbf{q},U_J)>(1-\delta)D(B_J).
    \end{equation}
\end{itemize}
\end{proposition}
\begin{proof}
\proofstep{it:cost-width}
For every nonempty set $J\subseteq\{0,\ldots,n\}$, define $B_J$ and $U_J$ as in~\eqref{eq:other} and put
\[
 m_J\triangleq\max\limits_{i\in J} W(A_i).
\]
For each partition $\mathcal P$ of $\{0,\ldots,n\}$, let
\begin{equation}\label{eq:partition-functional}
 \mathcal F(\mathcal P)\triangleq\sum\limits_{J\in\mathcal P}
 \left[\left(1+\frac{2C}{\delta}\right)W(B_J)-m_J\right].
\end{equation}
Since there are only finitely many partitions, we may choose a partition $\mathcal P$ minimizing $\mathcal F$. Denote by $J_0$ the block containing $0$.
For any block $J\in\mathcal P$, let $\mathcal P_J$ be the partition obtained by splitting $J$ into singletons. By minimality,
\begin{equation}\label{eq:split}
 0\le\mathcal F(\mathcal P_J)-\mathcal F(\mathcal P)
 =\frac{2C}{\delta}\left(\sum\limits_{i\in J}W(A_i)-W(B_J)\right)-W(B_J)+m_J.
\end{equation}
By the subadditivity of $\nu$ and the hypothesis on compact sets,
\[
 \nu(X)=\nu\left(B_J\cup\bigcup\limits_{i\in\{1,\ldots,n\}\setminus J} A_i\right)
 \le W(B_J)+\sum\limits_{i\in\{1,\ldots,n\}\setminus J}W(A_i).
\]
Consequently,
\[
 \begin{aligned}
 \sum\limits_{i\in J}W(A_i)-W(B_J)&\le\ind_J(0)W(A_0)+\sum\limits_{i=1}^n W(A_i)-\nu(X),\\
 m_J&\le\ind_J(0)W(A_0)+\max\limits_{1\le i\le n}W(A_i).
 \end{aligned}
\]
Combining these inequalities with~\eqref{eq:split} and~\eqref{eq:budget}, we obtain
\[
 W(B_J)\le m_J+\frac{2C}{\delta}\left(\sum\limits_{i\in J}W(A_i)-W(B_J)\right)
 \le q+\left(1+\frac{2C}{\delta}\right)\ind_J(0)W(A_0).
\]
In particular, our hypothesis gives $W(B_{J_0})<W(X)$. Thus $B_{J_0}\ne X$ and $\#\mathcal P\ge2$.
Moreover, $W(B_J)\le q$ for every $J\in\mathcal P\setminus\{J_0\}$.

\proofstep{it:cost-ends}
It remains to find $J\in\mathcal P\setminus\{J_0\}$ for which~\eqref{eq:ends} holds for every diametral pair.
Suppose to the contrary that for each $J\in\mathcal P\setminus\{J_0\}$ some diametral pair for $B_J$ fails to satisfy~\eqref{eq:ends}.
For every $J\in\mathcal P$ we have
\[
 U_J=\bigcup\limits_{I\in\mathcal P\setminus\{J\}}B_I,\qquad
 W(B_J)\le CD(B_J)<\infty,
\]
and each $B_J$ is compact and has positive diameter. Thus the family $\left(B_J\right)_{J\in\mathcal P}$ satisfies the hypotheses of Proposition~\ref{prop:merge} with $B_{J_0}$ indexed by $0$.
By~\eqref{eq:merge}, there exist a nonempty set $\mathcal S\subseteq\mathcal P\setminus\{J_0\}$ and a block $Z\in\mathcal P\setminus\mathcal S$ such that, with $\mathcal I\triangleq\mathcal S\cup\{Z\}$,
\begin{equation}\label{eq:saving}
 J'\triangleq\bigcup\limits_{J\in\mathcal I}J,\qquad
 \Delta\triangleq\sum\limits_{J\in\mathcal I}W(B_J)-W(B_{J'})
 \ge\frac{\delta}{2}\sum\limits_{J\in\mathcal S}D(B_J)>0.
\end{equation}
Merging the blocks in $\mathcal I$ into a single block gives the partition $\mathcal P'\triangleq(\mathcal P\setminus\mathcal I)\cup\{J'\}$.
Since $Z\subseteq J'$ and Gaussian width is monotone, we have, for every $J\in\mathcal S$,
\[
 m_Z\le m_{J'},\qquad m_J\le W(B_J)\le CD(B_J).
\]
Combining the minimality of $\mathcal P$ with~\eqref{eq:partition-functional} and~\eqref{eq:saving}, we obtain the contradiction
\begin{align*}
 0&\le\mathcal F(\mathcal P')-\mathcal F(\mathcal P)
 =-\left(1+\frac{2C}{\delta}\right)\Delta
 +\sum\limits_{J\in\mathcal I}m_J-m_{J'}\\
 &\le-\left(1+\frac{2C}{\delta}\right)\Delta+C\sum\limits_{J\in\mathcal S}D(B_J)\\
 &\le-\left(1+\frac{2C}{\delta}\right)\Delta+\frac{2C}{\delta}\Delta=-\Delta<0.\qedhere
\end{align*}
\end{proof}

\section{Partitions of purely unrectifiable sets}\label{sec:partition}

\begin{definition}\label{def:doubling}
Let $(Y,d)$ be a metric space and $K\subseteq Y$ a compact set. We say that $K$ is a \emph{doubling metric space} if there is an $L\in\N$ such that, for every $\mathbf{x}\in K$ and $r>0$, the set $B_r(\mathbf{x})\cap K$ can be covered by at most $L$ open balls of radius $\frac{r}{2}$ centered at points of $K$.
We call $L$ a \emph{doubling constant} for $K$.
\end{definition}

\begin{definition}\label{def:locallyflat}
Let $(Y,d)$ be a metric space and $F\subseteq Y$. A function $f\colon F\to\R$ is \emph{locally flat} on $F$ if for every $\varepsilon>0$ and every $\mathbf{z}\in F$ there exists $r>0$ such that
\[
 |f(\mathbf{x})-f(\mathbf{y})|\le\varepsilon d(\mathbf{x},\mathbf{y})
\]
for all $\mathbf{x},\mathbf{y}\in F\cap B_r(\mathbf{z})$.
\end{definition}

Building on Besicovitch's method of circle pairs~\cite[p.~321, Lemma~9]{Bes}, Bate and Valentine~\cite[p.~2, Introduction, and pp.~17--18, Definition~4.7]{BV} introduced the partitions used below. A \emph{Besicovitch partition} of a compact set $K$ consists of two nonempty compact sets $K^0,K^1$ with $K=K^0\mathbin{\dot\cup}K^1$, the distance between them and a pair of points realizing this distance.
Under the assumption that the $\HH^1$-measures of sufficiently small balls in the set are uniformly comparable to their radii, Bate and Valentine~\cite[p.~18, Proposition~4.8]{BV} obtained an estimate for a family of such partitions.
Lemma~\ref{lem:partition} does not require this assumption. We need only a single partition satisfying~\eqref{eq:partition}.

\Needspace{6\baselineskip}
\begin{lemma}\label{lem:diameter}
Let $(Y,d)$ be a metric space and $F\subseteq Y$ a nonempty compact set that is purely $1$-unrectifiable and satisfies $\HH^1(F)<\infty$.
Let $\nu$ be a finite Borel measure on $Y$, and let $M\ge2$ and $\beta>0$.
Suppose that for every decomposition $F=F^0\mathbin{\dot\cup}F^1$ into nonempty compact sets $F^0,F^1$ and every pair of points $\mathbf{x}\in F^0$, $\mathbf{y}\in F^1$ at distance $g\triangleq\dist(F^0,F^1)$ we have
\begin{equation}\label{eq:gap-mass}
 \nu(B_{Mg}(\mathbf{x}))\ge\beta g.
\end{equation}
Then
\begin{equation}\label{eq:diameter}
 D(F)\le\frac{20M}{\beta}\nu(Y).
\end{equation}
\end{lemma}
\begin{proof}
The assertion is immediate if $D(F)=0$. Suppose that $D(F)>0$ and choose a diametral pair $\mathbf{p},\mathbf{q}$ for $F$.
For every $S\subseteq\R$ and $u\in\Lip(S,F)$, the pure unrectifiability of $F$ and~\cite[p.~613, proof of Corollary~471E]{Fremlin} give
\[
 \HH^1_{d|_{F\times F}}(u(S))=\HH^1(F\cap u(S))=0.
\]
Thus $F$ with the induced metric is a purely $1$-unrectifiable compact metric space.
Applying~\cite[p.~3537, Theorem~2.1]{AGPP} to $F$ with $p=\mathbf{p}$ and $\delta=\frac{D(F)}{2}$, we obtain a locally flat $1$-Lipschitz function $f\colon F\to\R$ such that
\begin{equation}\label{eq:flat-osc}
 \osc\limits_F f\ge f(\mathbf{q})-f(\mathbf{p})
 \ge d(\mathbf{p},\mathbf{q})-\frac{D(F)}{2}=\frac{D(F)}{2}.
\end{equation}

Fix $\varepsilon>0$. Since $f$ is locally flat (Definition~\ref{def:locallyflat}), for each
$\mathbf{z}\in F$ there exists $r_{\mathbf{z}}>0$ such that for all
$\mathbf{x},\mathbf{y}\in F\cap B_{r_{\mathbf{z}}}(\mathbf{z})$ we have
\begin{equation}
	|f(\mathbf{x})-f(\mathbf{y})|
	\le\varepsilon d(\mathbf{x},\mathbf{y}).\label{1}
\end{equation}
By compactness of $F$, we can choose $m\in\N$ and
$\mathbf{z}_1,\ldots,\mathbf{z}_m\in F$ such that
\[
F\subseteq\bigcup\limits_{j=1}^m
B_{\frac{r_{\mathbf{z}_j}}{2}}(\mathbf{z}_j).
\]
Set $h_\varepsilon\triangleq\frac{1}{2}\min\limits_{1\le j\le m}r_{\mathbf{z}_j}$.
Let $\left(V_i\right)_{i\in\N}\in\mathcal C_{h_\varepsilon}^F(F)$ be an arbitrary cover of $F$ by closed sets.
For each $i\in\N$ with $V_i\ne\varnothing$, choose $j\in\{1,\ldots,m\}$ such that
\[
 V_i\cap B_{\frac{r_{\mathbf{z}_j}}{2}}(\mathbf{z}_j)\ne\varnothing.
\]
Since $D(V_i)<h_\varepsilon\le\frac{r_{\mathbf{z}_j}}{2}$, the triangle inequality gives $V_i\subseteq B_{r_{\mathbf{z}_j}}(\mathbf{z}_j)$, so~\eqref{1} yields $D(f(V_i))\le\varepsilon D(V_i)$. This inequality also holds when $V_i=\varnothing$.
The compact sets $f(V_i)$ cover $f(F)$, and hence
\[
 \LL^1(f(F))\le\sum\limits_{i=1}^\infty D(f(V_i))
 \le\varepsilon\sum\limits_{i=1}^\infty D(V_i).
\]
Taking the infimum over all such covers and using~\eqref{eq:H} and~\cite[p.~613, proof of Corollary~471E]{Fremlin}, we obtain
\[
 \LL^1(f(F))\le\varepsilon\HH_{D,h_\varepsilon}(F)\le\varepsilon\HH^1(F).
\]
Letting $\varepsilon\downarrow0$ gives $\LL^1(f(F))=0$.

Set $I\triangleq(\min\limits_F f,\max\limits_F f)\setminus f(F)$. Since $\LL^1(f(F))=0$, it follows from~\eqref{eq:flat-osc} that
\begin{equation}
	 \LL^1(I)=\osc\limits_F f\ge\frac{D(F)}{2}.\label{11}
\end{equation}
For each $t\in I$, set
\[
 F_t^0\triangleq\{\mathbf{x}\in F:f(\mathbf{x})<t\},\qquad
 F_t^1\triangleq\{\mathbf{x}\in F:f(\mathbf{x})>t\}.
\]
Since $f$ attains its maximum and minimum on $F$ and $t\notin f(F)$, the sets $F_t^0,F_t^1$ are nonempty and compact, and $F=F_t^0\mathbin{\dot\cup}F_t^1$.
For each $t\in I$, choose $\mathbf{x}_t\in F_t^0$ and $\mathbf{y}_t\in F_t^1$ such that
\[
 0<g_t\triangleq d(\mathbf{x}_t,\mathbf{y}_t)=\dist(F_t^0,F_t^1).
\]
By~\eqref{eq:gap-mass}, $\nu(B_{Mg_t}(\mathbf{x}_t))\ge\beta g_t$.

Since $0<Mg_t\le MD(F)$ for all $t\in I$, we may apply Stempak's covering argument~\cite[p.~445, Proposition~2.2 and the last paragraph of its proof]{Stempak} with $\kappa=2$ and $\delta=1$. This gives a set $I_0\subseteq I$ such that the open balls $\left(B_{Mg_v}(\mathbf{x}_v)\right)_{v\in I_0}$ are pairwise disjoint and for every $t\in I$ there is a $v\in I_0$ with
\begin{equation}\label{eq:ball-inclusion}
 B_{Mg_t}(\mathbf{x}_t)\subseteq B_{5Mg_v}(\mathbf{x}_v).
\end{equation}
Each of the selected balls has positive $\nu$-measure and $\nu(Y)<\infty$, so $I_0$ is at most countable.
Fix $t\in I$ and choose a corresponding $v\in I_0$. Since $M\ge2$, we have $\mathbf{x}_t,\mathbf{y}_t\in B_{Mg_t}(\mathbf{x}_t)$.
Combining~\eqref{eq:ball-inclusion} with $f(\mathbf{x}_t)<t<f(\mathbf{y}_t)$ and $\Lip(f)\le1$, we obtain
\[
 |t-f(\mathbf{x}_v)|
 \le\max\limits_{\mathbf{z}\in\{\mathbf{x}_t,\mathbf{y}_t\}}
 |f(\mathbf{z})-f(\mathbf{x}_v)|
 \le\max\limits_{\mathbf{z}\in\{\mathbf{x}_t,\mathbf{y}_t\}}d(\mathbf{z},\mathbf{x}_v)
 \le5Mg_v.
\]
Consequently,
\[
 I\subseteq\bigcup\limits_{v\in I_0}[f(\mathbf{x}_v)-5Mg_v,f(\mathbf{x}_v)+5Mg_v].
\]
By~\eqref{11}, \eqref{eq:gap-mass} and the disjointness of the selected balls,
\[
 \frac{D(F)}{2}\le\LL^1(I)
 \le10M\sum\limits_{v\in I_0}g_v
 \le\frac{10M}{\beta}\sum\limits_{v\in I_0}\nu(B_{Mg_v}(\mathbf{x}_v))
 \le\frac{10M}{\beta}\nu(Y).
\]
This proves~\eqref{eq:diameter}.
\end{proof}

\Needspace{6\baselineskip}
\begin{lemma}\label{lem:partition}
Let $(Y,d)$ be a metric space and $K\subseteq Y$ a compact set with $0<\HH^1(K)<\infty$. Suppose that $K$ is doubling and purely $1$-unrectifiable. Let $\eta$ be a finite Borel measure on $Y$ with $\eta(K)=0$.
Then for every $M\ge2$ and $c,h>0$ there exist nonempty compact sets $K^0,K^1$ and points $\mathbf{a}\in K^0$, $\mathbf{b}\in K^1$ such that
\begin{equation}\label{eq:partition}
 \begin{gathered}
 K=K^0\mathbin{\dot\cup}K^1,\qquad
 0<g\triangleq d(\mathbf{a},\mathbf{b})=\dist(K^0,K^1)<h,\qquad
 \eta(B_{Mg}(\mathbf{a}))<cg.
 \end{gathered}
\end{equation}
\end{lemma}
\begin{proof}
Fix $M\ge2$ and $c,h>0$. Suppose to the contrary that for every decomposition $K=K^0\mathbin{\dot\cup}K^1$ into nonempty compact sets $K^0,K^1$ and every pair $\mathbf{x}\in K^0$, $\mathbf{y}\in K^1$ satisfying
\[
 0<g\triangleq d(\mathbf{x},\mathbf{y})=\dist(K^0,K^1)<h,
\]
we have $\eta(B_{Mg}(\mathbf{x}))\ge cg$.

Fix $0<r<h$. For $\mathbf{x},\mathbf{y}\in K$, write $\mathbf{x}\sim_r\mathbf{y}$ if there exist $m\in\N$ and $\mathbf{x}_0,\ldots,\mathbf{x}_m\in K$ such that
\[
 \mathbf{x}_0=\mathbf{x},\qquad \mathbf{x}_m=\mathbf{y},\qquad
 \max\limits_{1\le i\le m}d(\mathbf{x}_{i-1},\mathbf{x}_i)<r.
\]
The sequence $(\mathbf{x},\mathbf{x})$ gives reflexivity. Reversing a sequence gives symmetry, and concatenating two sequences with a common endpoint gives transitivity.
Let $\mathcal P_r$ denote the family of equivalence classes of $\sim_r$. Since any two points at distance less than $r$ are equivalent, distinct classes are at distance at least $r$ from one another. Each class is therefore both open and closed in $K$.
By compactness of $K$, the open cover $\mathcal P_r$ admits a finite subcover.
Since the equivalence classes are nonempty and pairwise disjoint, this subcover must coincide with $\mathcal P_r$.
Thus $\#\mathcal P_r<\infty$.
Moreover, each $F\in\mathcal P_r$ is closed in $K$ and hence compact.

Fix $F\in\mathcal P_r$. Since $F\subseteq K$, the set $F$ is purely $1$-unrectifiable and $\HH^1(F)<\infty$.
Consider any decomposition $F=F^0\mathbin{\dot\cup}F^1$ into nonempty compact sets $F^0,F^1$ and any points $\mathbf{x}\in F^0$, $\mathbf{y}\in F^1$ with
\[
 g\triangleq d(\mathbf{x},\mathbf{y})=\dist(F^0,F^1).
\]
Since $\mathbf{x}\sim_r\mathbf{y}$, there is a finite sequence joining them in which consecutive points are at distance less than $r$. Each point of the sequence is equivalent to $\mathbf{x}$ and thus belongs to $F$. At some step two consecutive points lie in $F^0$ and $F^1$, respectively, so $0<g<r$.
As $F$ is relatively open in $K$, the set $K\setminus F^0=F^1\cup(K\setminus F)$ is nonempty and compact. Moreover, every point of $K\setminus F$ is at distance at least $r$ from $F$. Thus
\[
 \dist(F^0,K\setminus F^0)=\dist(F^0,F^1)=g<h.
\]
Applying our assumption to the partition $K=F^0\mathbin{\dot\cup}(K\setminus F^0)$ and noting that $B_{Mg}(\mathbf{x})\subseteq N_{Mr}^Y(F)$, we obtain
\[
 \bigl(\eta|_{N_{Mr}^Y(F)}\bigr)(B_{Mg}(\mathbf{x}))
 =\eta(B_{Mg}(\mathbf{x}))\ge cg.
\]
Thus the hypotheses of Lemma~\ref{lem:diameter} hold with $\nu=\eta|_{N_{Mr}^Y(F)}$ and $\beta=c$. By~\eqref{eq:diameter},
\begin{equation}\label{eq:class}
 D(F)\le\frac{20M}{c}\eta(N_{Mr}^Y(F)).
\end{equation}

Choose a doubling constant $L$ for $K$ as in Definition~\ref{def:doubling} and then choose $m\in\N$ with $2^m>6M$.
For $\mathbf{x}\in N_{Mr}^Y(K)$, set
\[
 \mathcal P_r(\mathbf{x})\triangleq\{F\in\mathcal P_r:\mathbf{x}\in N_{Mr}^Y(F)\}.
\]
Since $\mathcal P_r$ is a finite partition of $K$, we have
\[
 \min\limits_{F\in\mathcal P_r}\dist(\mathbf{x},F)=\dist(\mathbf{x},K)\le Mr,
\]
so $\mathcal P_r(\mathbf{x})\ne\varnothing$. For each $F\in\mathcal P_r(\mathbf{x})$, compactness of $F$ gives a point $\mathbf{z}_F\in F$ with $d(\mathbf{x},\mathbf{z}_F)=\dist(\mathbf{x},F)$. Set
\[
 U_{\mathbf{x}}\triangleq\{\mathbf{z}_F:F\in\mathcal P_r(\mathbf{x})\}\subseteq K.
\]
For any two distinct classes $F,F'\in\mathcal P_r(\mathbf{x})$, we have
\[
 r\le\dist(F,F')\le d(\mathbf{z}_F,\mathbf{z}_{F'})
 \le d(\mathbf{z}_F,\mathbf{x})+d(\mathbf{x},\mathbf{z}_{F'})\le2Mr.
\]
Fix $F_0\in\mathcal P_r(\mathbf{x})$. Then $U_{\mathbf{x}}\subseteq B_{3Mr}(\mathbf{z}_{F_0})\cap K$.
Iterating the doubling condition $m$ times, we can cover $U_{\mathbf{x}}$ by at most $L^m$ balls of radius $\frac{3Mr}{2^m}<\frac{r}{2}$. Each ball contains at most one point of $U_{\mathbf{x}}$, so
\[
 \sum\limits_{F\in\mathcal P_r}\ind_{N_{Mr}^Y(F)}(\mathbf{x})
 =\#\mathcal P_r(\mathbf{x})=\#U_{\mathbf{x}}\le L^m.
\]
Summing~\eqref{eq:class} over $F\in\mathcal P_r$ and using this bound, we obtain
\begin{align*}
 \sum\limits_{F\in\mathcal P_r}D(F)
 &\le\frac{20M}{c}\int\limits_{N_{Mr}^Y(K)}
 \sum\limits_{F\in\mathcal P_r}\ind_{N_{Mr}^Y(F)}(\mathbf{x})\dd\eta(\mathbf{x})\\
 &\le\frac{20M L^m}{c}\eta(N_{Mr}^Y(K))\xrightarrow[r\downarrow0]{}0,
\end{align*}
where the limit follows from $\eta(Y)<\infty$, $N_{Mr}^Y(K)\downarrow K$ and $\eta(K)=0$.
Fix $s>0$. For all sufficiently small $r$, the preceding estimate gives $D(F)<s$ for every $F\in\mathcal P_r$.
Since each $F$ is compact in $Y$, the family $\mathcal P_r$ is a finite cover of $K$ by closed sets. By~\eqref{eq:H},
\[
 0\le\HH_{D,s}(K)\le\sum\limits_{F\in\mathcal P_r}D(F)\xrightarrow[r\downarrow0]{}0.
\]
Hence $\HH_{D,s}(K)=0$ for every $s>0$. Letting $s\downarrow0$ gives $\HH^1(K)=0$, a contradiction.
\end{proof}

\Needspace{6\baselineskip}

\section{Lower densities in Hilbert spaces}\label{sec:density}

Throughout Lemmas~\ref{lem:uniform}--\ref{lem:adapted}, let $H$ be a separable real Hilbert space and $E\subseteq H$ a Borel set with $\HH^1(E)<\infty$.

Preiss and Ti\v{s}er~\cite[pp.~283--284, proof of Lemma~5]{PT} obtained uniform estimates analogous to~\eqref{eq:K0-lower} and~\eqref{eq:K0-upper} on a compact set of positive measure. They used the measure outside this set to bound the sum of the diameters of a family of pairwise disjoint sets.
For the decomposition of a Borel set of finite $\HH^1$-measure into a countably $1$-rectifiable part and a purely $1$-unrectifiable part, see~\cite[p.~285, proof of the proposition]{PT}.

\Needspace{6\baselineskip}
\begin{lemma}\label{lem:uniform}
Let $P\subseteq E$ be a Borel set of positive measure. Suppose that $\Theta_*^1(E,\mathbf{x})>\frac{1}{2}$ for $\HH^1$-almost every $\mathbf{x}\in P$.
Then there exist $0<a<\frac{1}{4}$, $r_0>0$ and a compact set $K_0\subseteq P$ of positive measure such that $2D(K_0)<r_0$ and the following assertions hold.
\begin{itemize}
  \item\label{it:uniform-lower} For every $\mathbf{x}\in K_0$ and $0<r<r_0$,
    \begin{subequations}\label{eq:K0}
    \begin{equation}\label{eq:K0-lower}
     \HH^1(E\cap B_r(\mathbf{x}))\ge(1+4a)r.
    \end{equation}
  \item\label{it:uniform-upper} If $V\subseteq H$ is a Borel set with $V\cap K_0\ne\varnothing$ and $D(V)<r_0$, then
    \begin{equation}\label{eq:K0-upper}
     \HH^1(E\cap V)\le(1+a)D(V).
    \end{equation}
    \end{subequations}
  \item\label{it:uniform-doubling} The set $K_0$ satisfies~\eqref{eq:pack}, and each of its nonempty compact subsets is a doubling metric space.
  \item\label{it:uniform-compare} Define $\HH_W$ on $K_0$ by~\eqref{eq:H} with $w=W$. For every Borel set $F\subseteq K_0$,
    \begin{equation}\label{eq:compareW}
     \HH^1(F)\le\HH_W(F)\le 8\sqrt{\pi}\HH^1(F).
    \end{equation}
  \item\label{it:uniform-local} For every $\varepsilon>0$ there exist a compact set $K\subseteq K_0$ of positive measure and a number $b>0$ such that $K=\supp(\HH^1|_K)$ and, for every compact set $F\subseteq K$ with $D(F)<b$,
    \begin{equation}\label{eq:localW}
     \HH_W(F)\le(1+\varepsilon)W(F).
    \end{equation}
\end{itemize}
\end{lemma}
\begin{proof}
\proofstep{it:uniform-lower}
For $a\in\Q\cap(0,\frac{1}{4})$ and $m\in\N$, set
\[
 G(a,m)\triangleq P\cap\bigcap\limits_{r\in\Q\cap(0,\frac{1}{m})}
 \{\mathbf{x}\in H:\HH^1(E\cap B_r(\mathbf{x}))\ge(1+4a)r\}.
\]
Fix $r>0$. For each $\mathbf{y}\in E$, the function $\mathbf{x}\mapsto\ind_{B_r(\mathbf{y})}(\mathbf{x})$ is lower semicontinuous on $H$. By Fatou's lemma, the function
\[
 \mathbf{x}\longmapsto\HH^1(E\cap B_r(\mathbf{x}))
 =\int\limits_E\ind_{B_r(\mathbf{y})}(\mathbf{x})\dd\HH^1(\mathbf{y})
\]
is lower semicontinuous as well. Thus $G(a,m)$ is Borel.
For $\HH^1$-almost every $\mathbf{x}\in P$ we can choose $a\in\Q\cap(0,\frac{1}{4})$ such that $1+4a<2\Theta_*^1(E,\mathbf{x})$.
By~\eqref{eq:H}, we then have $\mathbf{x}\in G(a,m)$ for all sufficiently large $m$.
Since $\HH^1(P)>0$ and there are only countably many pairs $(a,m)$, we can choose $a,m$ so that $\HH^1(G(a,m))>0$.
For $\mathbf{x}\in G(a,m)$ and $0<r<\frac{1}{m}$, take a sequence $\left(q_j\right)_{j\in\N}$ of positive rational numbers with $q_j\uparrow r$. By continuity from below,
\begin{equation}\label{eq:all-radii}
 \HH^1(E\cap B_r(\mathbf{x}))=\lim\limits_{j\to\infty}\HH^1(E\cap B_{q_j}(\mathbf{x}))\ge(1+4a)r.
\end{equation}

By the triangle inequality, for every nonempty bounded closed set $V\subseteq H$ and every $s>0$,
\[
 D(V)\le D(N_s^H(V))\le D(V)+2s.
\]
We may therefore apply Lemma~\ref{lem:local} with
\[
 Y=H,\qquad F=E,\qquad w=D,\qquad \xi=a,\qquad \varepsilon=\HH^1(G(a,m)),
\]
obtaining an open set $O$ and a constant $b_0>0$.
Set $r_0\triangleq\min\limits\{\frac{1}{m},b_0\}$. Since $\HH^1(E\cap O)<\HH^1(G(a,m))$, we have $\HH^1(G(a,m)\setminus O)>0$.
We can cover $H$ by countably many open balls of radius $\frac{r_0}{5}$. At least one of them meets $G(a,m)\setminus O$ in a set of positive measure.
By the inner regularity of the finite Borel measure $\HH^1|_E$~\cite[p.~245, (6) in the proof of Proposition~8.1.12]{Cohn}, this intersection contains a compact set $K_0$ of positive measure.
Then $2D(K_0)\le\frac{4r_0}{5}<r_0$, and~\eqref{eq:K0-lower} follows from~\eqref{eq:all-radii} since $K_0\subseteq G(a,m)$ and $r_0\le\frac{1}{m}$.

\proofstep{it:uniform-upper}
If a Borel set $V$ meets $K_0$ and $D(V)<r_0$, then $\overline V$ meets $E\setminus O$ and $D(\overline V)=D(V)<b_0$.
Hence~\eqref{eq:local} gives
\[
 \HH^1(E\cap V)\le\HH^1(E\cap \overline V)\le(1+a)D(V).
\]

\proofstep{it:uniform-doubling}
Fix $r>0$ and let $U\subseteq K_0$ be a finite $r$-separated set containing at least two points. Set
\[
 V\triangleq\bigcup\limits_{\mathbf{x}\in U}B_{\frac{r}{2}}(\mathbf{x}).
\]
These balls are pairwise disjoint. Since $r\le D(U)$, we have
\[
 D(V)\le D(U)+r\le2D(K_0)<r_0.
\]
By~\eqref{eq:K0-lower} and~\eqref{eq:K0-upper},
\[
 (1+4a)\frac{r}{2}\#U\le\HH^1(E\cap V)\le(1+a)(D(U)+r).
\]
Since $1+a<1+4a$, it follows that $\#U\le2+\frac{2D(U)}{r}$. This inequality also holds when $\#U=1$, proving~\eqref{eq:pack}.
Now let $K'\subseteq K_0$ be a nonempty compact set, $\mathbf{x}\in K'$ and $r>0$. By~\eqref{eq:pack}, every nonempty finite $\frac{r}{2}$-separated set $U$ in $K'\cap B_r(\mathbf{x})$ satisfies
\[
 \#U\le2+\frac{4D(U)}{r}\le10.
\]
Choose such a set $U$ of largest cardinality. By maximality,
\[
 K'\cap B_r(\mathbf{x})\subseteq\bigcup\limits_{\mathbf{y}\in U}B_{\frac{r}{2}}(\mathbf{y}),
\]
so $K'$ is a doubling metric space.

\proofstep{it:uniform-compare}
By Lemma~\ref{lem:widthnet}~\ref{it:net-width} and~\ref{it:net-neighborhood}, the function $W$ of Definition~\ref{def:width} satisfies $D\le W\le 8\sqrt{\pi}D$ and~\eqref{eq:Wcont} on $K_0$.
For each cover in~\eqref{eq:H}, compare the sums term by term, take infima and let $h\downarrow0$. Since isometric embeddings preserve Hausdorff measure~\cite[p.~613, proof of Corollary~471E]{Fremlin}, this gives~\eqref{eq:compareW}.
In particular, $0<\HH_W(K_0)<\infty$.

\proofstep{it:uniform-local}
Given $\varepsilon>0$, apply Lemma~\ref{lem:local} with $Y=F=K_0$, $w=W$ and $\xi=\varepsilon$
to obtain $b>0$ and a relatively open set $O_1\subseteq K_0$ such that $\HH_W(O_1)<\frac{\HH_W(K_0)}{2}$ and~\eqref{eq:local} holds.
Set $K_1\triangleq K_0\setminus O_1$. By~\eqref{eq:compareW},
\[
 \HH^1(K_1)\ge\frac{\HH_W(K_1)}{8\sqrt{\pi}}>\frac{\HH_W(K_0)}{16\sqrt{\pi}}>0.
\]
Let $K\triangleq\supp(\HH^1|_{K_1})$. Since $K_1$ is closed, $K\subseteq K_1$.
By~\eqref{eq:nbhd}, $K_1\setminus K$ is the union of the $\HH^1$-null members of any countable base for the topology of $K_1$. Hence $\HH^1|_K=\HH^1|_{K_1}$, so $K$ is a compact set of positive measure and $K=\supp(\HH^1|_K)$.
Since $K\subseteq K_0\setminus O_1$, it follows from~\eqref{eq:local} that for every nonempty compact set $F\subseteq K$ with $D(F)<b$,
\[
 \HH_W(F)\le(1+\varepsilon)W(F).
\]
Both sides vanish when $F=\varnothing$.
\end{proof}

In Lemmas~\ref{lem:oneside}--\ref{lem:adapted} we fix $a,r_0,K_0$ as in Lemma~\ref{lem:uniform}.
By~\eqref{eq:pack}, Lemma~\ref{lem:widthnet}~\ref{it:net-width} and~\eqref{eq:Wcont}, every nonempty compact set $F\subseteq K_0$ satisfies
\begin{equation}\label{eq:K}
 D(F)\le W(F)\le 8\sqrt{\pi}D(F),\qquad
 \lim\limits_{s\downarrow0}W(N_s^{K_0}(F))=W(F).
\end{equation}
For nonempty compact sets $A_0\subseteq X\subseteq K_0$ and $s>0$, set
\begin{equation}\label{eq:exterior}
 G_s(X,A_0)\triangleq
 \bigcup\limits_{\mathbf{x}\in X\setminus A_0}\bigl(B_s(\mathbf{x})\setminus X\bigr).
\end{equation}
Since $X$ is closed, $G_s(X,A_0)$ is open.

\begin{lemma}\label{lem:oneside}
Let $K\subseteq K_0$ be a compact set with $K=\supp(\HH^1|_K)$. Suppose that $K=K^0\mathbin{\dot\cup}K^1$, where $K^0,K^1$ are nonempty compact sets.
Choose $\mathbf{a}\in K^0$ and $\mathbf{b}\in K^1$ such that
\[
 g\triangleq d(\mathbf{a},\mathbf{b})=\dist(K^0,K^1).
\]
Suppose that $R>2$ and $0<t<\frac{1}{2}$ satisfy
\begin{equation}\label{eq:choice}
 (1+a)(1+t)(R+1)<(1+4a)(R-2)
\end{equation}
and
\begin{equation}\label{eq:side-assumptions}
 2(R+1)g<r_0,\qquad \HH^1((E\setminus K)\cap B_{(R+1)g}(\mathbf{a}))\le ag.
\end{equation}
Then there exist compact sets $A_0\subseteq X\subseteq K$ such that $X$ has no isolated points and
\begin{equation}\label{eq:oneside}
 \begin{gathered}
 g<D(X)\le2Rg,\qquad 0<D(A_0)\le4tg,\\
 G_{t^2g}(X,A_0)\subseteq B_{(R+1)g}(\mathbf{a})\setminus K.
 \end{gathered}
\end{equation}
\end{lemma}
\begin{proof}
For $r,u>0$, set
\[
 S(r,u)\triangleq\{\mathbf{x}\in H:|d(\mathbf{x},\mathbf{a})-r|<u\}.
\]
For $2g\le r\le Rg$, the inequality $t(1+t)<1$ and~\eqref{eq:side-assumptions} give
\[
 S(r,t(1+t)g)\subseteq B_{(R+1)g}(\mathbf{a}),\qquad
 D(B_{(R+1)g}(\mathbf{a}))\le2(R+1)g<r_0.
\]
Since $(\mathbf{x},r)\mapsto|d(\mathbf{x},\mathbf{a})-r|$ is continuous, Tonelli's theorem, together with~\eqref{eq:K0-upper} and~\eqref{eq:choice}, gives
\begin{align*}
 &\int\limits_{2g}^{Rg}\HH^1(E\cap S(r,t(1+t)g))\dd r\\
 &\quad=\int\limits_{E\cap B_{(R+1)g}(\mathbf{a})}
 \int\limits_{2g}^{Rg}\ind_{\{|d(\mathbf{x},\mathbf{a})-r|<t(1+t)g\}}\dd r\dd\HH^1(\mathbf{x})\\
 &\quad\le 2t(1+t)g\,\HH^1(E\cap B_{(R+1)g}(\mathbf{a}))\\
 &\quad\le4t(1+t)(1+a)(R+1)g^2<4(1+4a)tg\,(R-2)g.
\end{align*}
Thus there exists $r\in[2g,Rg]$ such that
\begin{equation}\label{eq:shell-mass}
 \HH^1(E\cap S(r,t(1+t)g))<4(1+4a)tg.
\end{equation}
We claim that for some $\sigma\in\{0,1\}$,
\begin{equation}\label{eq:thin}
 D(K^\sigma\cap S(r,t^2g))\le2tg.
\end{equation}
Otherwise, we could choose two points at distance greater than $2tg$ in each of the sets $K^0\cap S(r,t^2g)$ and $K^1\cap S(r,t^2g)$.
Since the distance between these sets is at least $g>2tg$, the open balls of radius $tg$ centered at the four points would be pairwise disjoint.
By the triangle inequality and the identity $tg+t^2g=t(1+t)g$, all four balls would lie in $S(r,t(1+t)g)$. By~\eqref{eq:K0-lower}, this would give
\[
 \HH^1(E\cap S(r,t(1+t)g))\ge4(1+4a)tg,
\]
contrary to~\eqref{eq:shell-mass}.

Take $\mathbf{p}\in\{\mathbf{a},\mathbf{b}\}\cap K^\sigma$ and set
\[
 X\triangleq\overline{K^\sigma\cap B_r(\mathbf{a})}.
\]
Since $\dist(K^0,K^1)=g$ and $d(\mathbf{p},\mathbf{a})\le g\le\frac{r}{2}$, we have
\begin{equation}\label{eq:side-inclusions}
 B_g(\mathbf{p})\cap K\subseteq K^\sigma\cap B_r(\mathbf{a})
 \subseteq X\subseteq K^\sigma\cap\overline B_r(\mathbf{a}).
\end{equation}
Hence $X$ is nonempty and compact, with $D(X)\le2Rg$. Since $B_g(\mathbf{p})\subseteq B_{(R+1)g}(\mathbf{a})$, it follows from~\eqref{eq:side-assumptions} that
$\HH^1((E\setminus K)\cap B_g(\mathbf{p}))\le ag$. Combining this with~\eqref{eq:K0-lower} and~\eqref{eq:K0-upper}, we obtain
\[
 (1+a)D(X)\ge\HH^1(X)\ge\HH^1(E\cap B_g(\mathbf{p}))-ag
 \ge(1+3a)g>(1+a)g.
\]
Thus $D(X)>g$. Let $\mathbf{x}\in X$ and $\rho>0$. Since $K^\sigma$ is relatively open in $K$,
the set $K^\sigma\cap B_r(\mathbf{a})\cap B_\rho(\mathbf{x})$ is nonempty and relatively open in $K$.
It has positive measure since $K=\supp(\HH^1|_K)$. As $\HH^1(\{\mathbf{x}\})=0$, it follows that $X$ has no isolated points.

If $X\cap S(r,t^2g)\ne\varnothing$, choose $\mathbf{z}$ in this intersection. Otherwise take any $\mathbf{z}\in X$.
Set $A_0\triangleq X\cap\overline B_{2tg}(\mathbf{z})$.
By~\eqref{eq:side-inclusions}, \eqref{eq:thin} and the fact that $X$ has no isolated points,
\[
 X\cap S(r,t^2g)\subseteq A_0,\qquad 0<D(A_0)\le4tg.
\]
If $\mathbf{x}\in X\setminus A_0$, then $\mathbf{x}\notin S(r,t^2g)$, so~\eqref{eq:side-inclusions} implies that $d(\mathbf{x},\mathbf{a})\le r-t^2g$.
Thus $B_{t^2g}(\mathbf{x})\subseteq B_r(\mathbf{a})$. Since $t^2g<g$, this ball is disjoint from $K^{1-\sigma}$, whence
\[
 B_{t^2g}(\mathbf{x})\cap K\subseteq B_r(\mathbf{a})\cap K^\sigma\subseteq X.
\]
The inclusion in~\eqref{eq:oneside} now follows from $r\le Rg$ and~\eqref{eq:exterior}.
\end{proof}

Preiss and Ti\v{s}er~\cite[pp.~286--287, proof of the main theorem]{PT} chose disjoint open balls centered at two points so that the sum of their radii was equal to the distance between the points. The idea of comparing the sum of the radii of disjoint balls with a diameter also occurs in Farag~\cite[p.~22, \S\,4.2]{Farag}.

\Needspace{6\baselineskip}
\begin{lemma}\label{lem:outside}
Let $B,U\subseteq K_0$ be nonempty compact sets with $D(B)>0$.
If a diametral pair $\mathbf{p},\mathbf{q}$ for $B$ satisfies
\[
 \dist(\mathbf{p},U)+\dist(\mathbf{q},U)>\frac{1+3a}{1+4a}D(B),
\]
then there exists $\mathbf{x}\in\{\mathbf{p},\mathbf{q}\}\setminus U$ such that
\begin{equation}\label{eq:outside}
 \HH^1\bigl((E\setminus(B\cup U))\cap B_{D(B)}(\mathbf{x})\bigr)>aD(B).
\end{equation}
\end{lemma}
\begin{proof}
Set
\[
 u\triangleq\min\limits\{\dist(\mathbf{p},U),D(B)\},\qquad
 v\triangleq\min\limits\{\dist(\mathbf{q},U),D(B)-u\}.
\]
The definitions of $u,v$ and the hypothesis give
\[
 \frac{1+3a}{1+4a}D(B)<u+v
 =\min\limits\{\dist(\mathbf{p},U)+\dist(\mathbf{q},U),D(B)\}\le D(B).
\]
Since $u+v\le d(\mathbf{p},\mathbf{q})$, the balls $B_u(\mathbf{p})$ and $B_v(\mathbf{q})$ are disjoint. By the choice of $u,v$, both balls are disjoint from $U$.
Denote their union by $V$. Then $V\cap(B\cup U)\subseteq B$.
Recall from~\eqref{eq:metric} that $B_0(\mathbf{x})=\varnothing$. Since $D(B)\le D(K_0)<r_0$, we obtain from~\eqref{eq:K0-lower} and~\eqref{eq:K0-upper} that
\begin{align*}
 &\HH^1\bigl((E\setminus(B\cup U))\cap V\bigr)\\
 &\quad\ge\HH^1(E\cap B_u(\mathbf{p}))+\HH^1(E\cap B_v(\mathbf{q}))-\HH^1(B)\\
 &\quad\ge(1+4a)(u+v)-(1+a)D(B)\\
 &\quad>(1+3a)D(B)-(1+a)D(B)=2aD(B).
\end{align*}
Hence for some $(\mathbf{x},r)\in\{(\mathbf{p},u),(\mathbf{q},v)\}$ we have
\[
 \HH^1\bigl((E\setminus(B\cup U))\cap B_r(\mathbf{x})\bigr)>aD(B).
\]
In particular, $r>0$. Since $B_r(\mathbf{x})\cap U=\varnothing$ and $r\le D(B)$, we have $\mathbf{x}\notin U$ and~\eqref{eq:outside} follows.
\end{proof}

\Needspace{6\baselineskip}
\begin{lemma}\label{lem:adapted}
Let $A_0\subseteq X\subseteq K_0$ be nonempty compact sets, and suppose that $X$ has no isolated points.
If $0<s<r_0$, $0<\tau<\frac{as}{3}$ and $\HH^1(E\cap G_s(X,A_0))<\tau$,
then there exist $n\in\N$ and compact sets $A_1,\ldots,A_n$ of positive diameter with the following properties.
\begin{itemize}
  \item\label{it:adapted-width} The sets $A_1,\ldots,A_n$ satisfy
    \begin{equation}\label{eq:covercost}
     \begin{gathered}
     X=\bigcup\limits_{i=1}^{n}A_i,\qquad
     \max\limits_{1\le i\le n}W(A_i)\le\frac{48\sqrt{\pi}}{a}\tau,\\
     \sum\limits_{i=1}^{n}W(A_i)\le\HH_W(X)+\left(1+\frac{48\sqrt{\pi}}{a}\right)\tau.
     \end{gathered}
    \end{equation}
  \item\label{it:adapted-cover} Let $\mathbf{x}\in X\setminus A_0$ and $0<r\le s$. If
    $\HH^1((E\setminus X)\cap B_r(\mathbf{x}))>ar$,
    then
    \begin{equation}\label{eq:catch}
     \mathbf{x}\in\bigcup\limits_{\substack{1\le i\le n\\D(A_i)>r}}A_i.
    \end{equation}
\end{itemize}
\end{lemma}
\begin{proof}
\proofstep{it:adapted-width}
By~\eqref{eq:H} and~\eqref{eq:compareW},
\[
 \HH_{W,\frac{\tau}{2}}(X)\le\HH_W(X)\le 8\sqrt{\pi}\HH^1(X)<\infty.
\]
We can therefore choose a nonempty set $I\subseteq\N$ and a family $\left(V_i\right)_{i\in I}$ of nonempty closed subsets of $K_0$
such that $D(V_i)<\frac{\tau}{2}$ for each $i\in I$ and
\begin{equation}\label{eq:initial-cover}
 X\subseteq\bigcup\limits_{i\in I}V_i,\qquad
 \sum\limits_{i\in I}W(V_i)\le\HH_W(X)+\frac{\tau}{2}.
\end{equation}
By~\eqref{eq:K}, for each $i\in I$ we can choose $0<h_i<\frac{\tau}{4}$ such that
\begin{equation}\label{eq:enlarge}
 W(N_{h_i}^{K_0}(V_i))\le W(V_i)+2^{-i-1}\tau.
\end{equation}
For each $i\in I$, let
\[
 U_i\triangleq\{\mathbf{x}\in X:\dist(\mathbf{x},V_i)<h_i\}.
\]
Since $\left(U_i\right)_{i\in I}$ is a relatively open cover of the compact set $X$, we can choose $N\in\N$ and distinct indices $i_j\in I$, $1\le j\le N$, such that each $U_{i_j}$ is nonempty and
\[
 X=\bigcup\limits_{j=1}^N U_{i_j}.
\]
For $1\le j\le N$, set $A_j\triangleq\overline{U_{i_j}}$. As $X$ has no isolated points, each $U_{i_j}$ contains at least two points.
Since $A_j\subseteq X\cap N_{h_{i_j}}^{K_0}(V_{i_j})$, we obtain from~\eqref{eq:K} that
\begin{equation}\label{eq:initial-width}
 0<D(A_j)\le D(V_{i_j})+2h_{i_j}<\tau,\qquad
 W(A_j)\le 8\sqrt{\pi}D(A_j)<8\sqrt{\pi}\tau.
\end{equation}
By the monotonicity of $W$ and~\eqref{eq:enlarge},
\[
 \sum\limits_{j=1}^N W(A_j)
 \le \sum\limits_{i\in I}W(V_i)+\tau\sum\limits_{i\in I}2^{-i-1}
 \le \sum\limits_{i\in I}W(V_i)+\frac{\tau}{2}.
\]
Combining this with~\eqref{eq:initial-cover}, we obtain
\begin{equation}\label{eq:first}
 X=\bigcup\limits_{j=1}^N A_j,\qquad
 0<d_*\triangleq\min\limits_{1\le j\le N}D(A_j),\qquad
 \sum\limits_{j=1}^N W(A_j)\le\HH_W(X)+\tau.
\end{equation}

For $\mathbf{x}\in X\setminus A_0$, set
\[
 \begin{aligned}
 J_{\mathbf{x}}&\triangleq\{r\in[d_*,s]:\HH^1((E\setminus X)\cap B_r(\mathbf{x}))>ar\},\\
 \mathcal E&\triangleq\{\mathbf{x}\in X\setminus A_0:J_{\mathbf{x}}\ne\varnothing\}.
 \end{aligned}
\]
If $\mathcal E=\varnothing$, take $n=N$. Then~\eqref{eq:covercost} follows from~\eqref{eq:initial-width} and~\eqref{eq:first}.
Suppose now that $\mathcal E\ne\varnothing$. For $\mathbf{x}\in\mathcal E$, set $s_{\mathbf{x}}\triangleq\sup\limits J_{\mathbf{x}}$.
For every $r\in J_{\mathbf{x}}$,
\[
 ar<\HH^1((E\setminus X)\cap B_r(\mathbf{x}))\le\HH^1((E\setminus X)\cap B_{s_{\mathbf{x}}}(\mathbf{x})).
\]
Taking the supremum over $r$ and using $s_{\mathbf{x}}\le s$ and~\eqref{eq:exterior}, we obtain
\begin{equation}\label{eq:bad}
 ad_*\le as_{\mathbf{x}}\le\HH^1((E\setminus X)\cap B_{s_{\mathbf{x}}}(\mathbf{x}))
 \le\HH^1(E\cap G_s(X,A_0))<\tau<\frac{as}{3}.
\end{equation}
Thus $d_*\le s_{\mathbf{x}}<3s_{\mathbf{x}}<s$, so $3s_{\mathbf{x}}\notin J_{\mathbf{x}}$. Consequently,
\begin{equation}\label{eq:triple-ball}
 \HH^1((E\setminus X)\cap B_{3s_{\mathbf{x}}}(\mathbf{x}))\le3as_{\mathbf{x}}.
\end{equation}

Applying the covering lemma of Stempak~\cite[p.~445, Proposition~2.2]{Stempak} with $\kappa=2$ and $\delta=1$, we select a pairwise disjoint subfamily of $\left(B_{s_{\mathbf{x}}}(\mathbf{x})\right)_{\mathbf{x}\in\mathcal E}$ such that each ball in the original family meets a selected ball of at least half its radius.
The centers of the selected balls form a $d_*$-separated subset of the compact set $X$, so the subfamily is finite. Since $\mathcal E\ne\varnothing$, we may write $p\in\N$ for the number of selected balls. Set $n\triangleq N+p$ and denote their centers by $\left(\mathbf{y}_i\right)_{i\in\{N+1,\ldots,n\}}$.
For $N<i\le n$, let
\[
 A_i\triangleq X\cap\overline B_{3s_{\mathbf{y}_i}}(\mathbf{y}_i).
\]
Since $A_i\subseteq K_0$, we have $D(A_i)<r_0$. Also, $3s_{\mathbf{y}_i}<s<r_0$.
Using the inclusion $B_{3s_{\mathbf{y}_i}}(\mathbf{y}_i)\cap X\subseteq A_i$ together with~\eqref{eq:triple-ball}, \eqref{eq:K0-lower} and~\eqref{eq:K0-upper}, we obtain
\[
 (1+a)D(A_i)\ge\HH^1(A_i)
 \ge\HH^1(E\cap B_{3s_{\mathbf{y}_i}}(\mathbf{y}_i))-3as_{\mathbf{y}_i}
 \ge3(1+3a)s_{\mathbf{y}_i}.
\]
Hence
\begin{equation}\label{eq:added-diameter}
 D(A_i)\ge\frac{3(1+3a)}{1+a}s_{\mathbf{y}_i}>2s_{\mathbf{y}_i}>0.
\end{equation}

For $N<i\le n$, we have $D(A_i)\le6s_{\mathbf{y}_i}$. The sets $\left(B_{s_{\mathbf{y}_i}}(\mathbf{y}_i)\setminus X\right)_{i\in\{N+1,\ldots,n\}}$ are pairwise disjoint and contained in $G_s(X,A_0)$. By~\eqref{eq:K} and~\eqref{eq:bad},
\begin{align*}
 \sum\limits_{i=N+1}^n W(A_i)
 &\le48\sqrt{\pi}\sum\limits_{i=N+1}^n s_{\mathbf{y}_i}\\
 &\le\frac{48\sqrt{\pi}}{a}\sum\limits_{i=N+1}^n\HH^1((E\setminus X)\cap B_{s_{\mathbf{y}_i}}(\mathbf{y}_i))\\
 &\le\frac{48\sqrt{\pi}}{a}\HH^1(E\cap G_s(X,A_0))<\frac{48\sqrt{\pi}}{a}\tau.
\end{align*}
Together with~\eqref{eq:initial-width} and~\eqref{eq:first}, this proves~\eqref{eq:covercost}.

\proofstep{it:adapted-cover}
Fix $\mathbf{x}\in X\setminus A_0$ and $0<r\le s$ such that $\HH^1((E\setminus X)\cap B_r(\mathbf{x}))>ar$.
If $r<d_*$, then by~\eqref{eq:first} we have $\mathbf{x}\in A_j$ for some $1\le j\le N$, and $D(A_j)\ge d_*>r$.
If $r\ge d_*$, then $r\in J_{\mathbf{x}}$ and hence $\mathbf{x}\in\mathcal E$.
By the choice of the subfamily, there is $N<i\le n$ such that
\[
 B_{s_{\mathbf{x}}}(\mathbf{x})\cap B_{s_{\mathbf{y}_i}}(\mathbf{y}_i)\ne\varnothing,\qquad
 s_{\mathbf{x}}\le2s_{\mathbf{y}_i}.
\]
Combining this with~\eqref{eq:added-diameter}, we get
\[
 d(\mathbf{x},\mathbf{y}_i)<s_{\mathbf{x}}+s_{\mathbf{y}_i}\le3s_{\mathbf{y}_i},\qquad
 D(A_i)>2s_{\mathbf{y}_i}\ge s_{\mathbf{x}}\ge r.
\]
Thus $\mathbf{x}\in A_i$ and $D(A_i)>r$, proving~\eqref{eq:catch}.
\end{proof}

Preiss and Ti\v{s}er~\cite[p.~280, Definition~2 and Remark~(ii) below it, and p.~285, proposition]{PT} introduced a condition on pairs of sets satisfying certain hypotheses. For every such pair, there exists an open set $U$ meeting both sets such that the measure of the part of $U$ outside their union exceeds a fixed positive multiple of $D(U)$.
For two compact sets, De Lellis et al.~\cite[authors' manuscript, pp.~17--19, Definitions~6.2 and~6.4 and Propositions~6.3 and~6.5]{DL} considered a similar condition with balls in place of open sets.
In the next proposition we consider only partitions of a particular compact set $K$. We estimate the measure of $E\setminus K$ in a ball centered at one of two points realizing the distance between the two parts, with radius a fixed multiple of that distance.

\Needspace{6\baselineskip}
\begin{proposition}\label{prop:density}
Let $H$ be a real or complex Hilbert space and let $P\subseteq E\subseteq H$ be Borel sets with $0<\HH^1(P)\le\HH^1(E)<\infty$. Suppose that for $\HH^1$-almost every $\mathbf{x}\in P$,
\[
 \Theta_*^1(E,\mathbf{x})>\frac{1}{2}.
\]
Then there exist a compact set $K\subseteq P$ of positive measure and constants $M\ge2$ and $c,h>0$ with the following properties. The set $K$ is doubling in the induced metric and satisfies~\eqref{eq:pack}. Let $K^0,K^1$ be any nonempty compact sets with $K=K^0\mathbin{\dot\cup}K^1$.
If $\mathbf{a}\in K^0$, $\mathbf{b}\in K^1$ and
\[
 g\triangleq d(\mathbf{a},\mathbf{b})=\dist(K^0,K^1)<h,
\]
then
\begin{equation}\label{eq:lower}
 \HH^1\bigl((E\setminus K)\cap B_{Mg}(\mathbf{a})\bigr)\ge cg.
\end{equation}
\end{proposition}
\begin{proof}
If $H$ is complex, we equip it with the real inner product $\operatorname{Re}\ip{\cdot}{\cdot}$, which induces the same norm.
Since $\HH^1(E)<\infty$, for each $m\in\N$ we can choose a sequence of closed sets $\left(V_{m,i}\right)_{i\in\N}\in\mathcal C^H_{\frac{1}{m}}(E)$ by~\eqref{eq:H}.
Choose one point from each nonempty intersection $E\cap V_{m,i}$ and let $T$ be the resulting countable set. Then $\dist(\mathbf{x},T)<\frac{1}{m}$ for every $\mathbf{x}\in E$ and every $m\in\N$.
Thus $T$ is dense in $E$, and
\[
 H_0\triangleq\overline{\operatorname{span}_{\R}E}
 =\overline{\operatorname{span}_{\Q}T}
\]
is a separable real Hilbert space.
Balls in $H_0$ are the intersections of the corresponding balls in $H$ with $H_0$, and isometric embeddings preserve Hausdorff measure~\cite[p.~613, proof of Corollary~471E]{Fremlin}.
Replacing $H$ by $H_0$ therefore leaves both the lower densities and~\eqref{eq:lower} unchanged. Henceforth we assume that $H$ is a separable real Hilbert space.

Take $a,r_0,K_0$ as in Lemma~\ref{lem:uniform} and choose $R>3+\frac{1}{a}$.
Since
\[
 (1+4a)(R-2)-(1+a)(R+1)=3a(R-3)-3>0,
\]
we can choose $0<t<\frac{1}{2}$ such that~\eqref{eq:choice} holds and
\begin{equation}\label{eq:small-t}
 t^2+32\sqrt{\pi}t\left(1+\frac{16\sqrt{\pi}(1+4a)}{a}\right)<1.
\end{equation}
Next choose $c>0$ such that
\begin{equation}\label{eq:tolerance}
 3c<at^2,\qquad
 \left(1+\frac{16\sqrt{\pi}(1+4a)}{a}\right)\left(1+\frac{48\sqrt{\pi}}{a}+16\sqrt{\pi}(1+a)R\right)c<t^2.
\end{equation}
By Lemma~\ref{lem:uniform}~\ref{it:uniform-local} with $\varepsilon=c$, there exist a compact set $K\subseteq K_0$ of positive measure and a number $b>0$ such that $K=\supp(\HH^1|_K)$ and~\eqref{eq:localW} holds.
Then $K$ satisfies~\eqref{eq:pack} and is a doubling metric space. Choose $h>0$ such that
\begin{equation}\label{eq:small-h}
 2(R+1)h<\min\limits\{r_0,b\}.
\end{equation}

Suppose that~\eqref{eq:lower} fails for $M=R+1$. Then there exist nonempty compact sets $K^0,K^1$ and points $\mathbf{a}\in K^0$, $\mathbf{b}\in K^1$ such that
\[
 \begin{gathered}
 K=K^0\mathbin{\dot\cup}K^1,\qquad 0<g=d(\mathbf{a},\mathbf{b})=\dist(K^0,K^1)<h,\\
 \HH^1((E\setminus K)\cap B_{(R+1)g}(\mathbf{a}))<cg.
 \end{gathered}
\]
By~\eqref{eq:tolerance}, $c<a$. Since $g<h$, we have $2(R+1)g<r_0$ by~\eqref{eq:small-h}. By Lemma~\ref{lem:oneside} there exist compact sets $A_0\subseteq X\subseteq K$ such that $X$ has no isolated points and~\eqref{eq:oneside} holds. It follows that
\[
 \HH^1(E\cap G_{t^2g}(X,A_0))\le\HH^1((E\setminus K)\cap B_{(R+1)g}(\mathbf{a}))<cg<\frac{at^2g}{3}.
\]
Since $0<t^2g<r_0$, we can apply Lemma~\ref{lem:adapted} with $s=t^2g$ and $\tau=cg$ to obtain $n\in\N$ and compact sets $A_1,\ldots,A_n$ of positive diameter satisfying~\eqref{eq:covercost} and~\eqref{eq:catch}.

Set $\nu\triangleq\frac{1}{1+c}\HH_W|_X$. By the Carath\'eodory construction~\cite[pp.~169--170, \S\,2.10.1]{Fed} and~\eqref{eq:compareW}, $\nu$ is a finite Borel measure on $X$.
Since $g<h$, we have $D(X)\le2Rg<b$ by~\eqref{eq:oneside} and~\eqref{eq:small-h}. As $X\subseteq K$, it follows from~\eqref{eq:localW} and~\eqref{eq:K} that for every nonempty compact set $F\subseteq X$,
\[
 \nu(F)\le W(F)\le 8\sqrt{\pi}D(F).
\]
Moreover, by~\eqref{eq:compareW} and~\eqref{eq:K0-upper},
\[
 \HH_W(X)\le 8\sqrt{\pi}\HH^1(X)\le 8\sqrt{\pi}(1+a)D(X)\le16\sqrt{\pi}(1+a)Rg.
\]
Combining this with~\eqref{eq:covercost}, we obtain
\begin{equation}\label{eq:width-excess}
 \begin{aligned}
 \sum\limits_{i=1}^n W(A_i)-\nu(X)
 &\le\left(1+\frac{48\sqrt{\pi}}{a}\right)cg+\frac{c}{1+c}\HH_W(X)\\
 &\le\left(1+\frac{48\sqrt{\pi}}{a}+16\sqrt{\pi}(1+a)R\right)cg.
 \end{aligned}
\end{equation}
In Proposition~\ref{prop:cost} take $C=8\sqrt{\pi}$ and $\delta=\frac{a}{1+4a}$. Then~\eqref{eq:budget} reads
\[
 q=\max\limits_{1\le i\le n}W(A_i)
 +\frac{16\sqrt{\pi}(1+4a)}{a}\left(\sum\limits_{i=1}^n W(A_i)-\nu(X)\right).
\]
By~\eqref{eq:covercost}, \eqref{eq:K} and~\eqref{eq:oneside},
\[
 \max\limits_{1\le i\le n}W(A_i)\le\frac{48\sqrt{\pi}cg}{a},\qquad
 W(A_0)\le32\sqrt{\pi}tg.
\]
Substituting the bound for the maximum and~\eqref{eq:width-excess} into~\eqref{eq:budget} and using~\eqref{eq:tolerance}, we obtain
\[
 q\le\left(1+\frac{16\sqrt{\pi}(1+4a)}{a}\right)
 \left(1+\frac{48\sqrt{\pi}}{a}+16\sqrt{\pi}(1+a)R\right)cg<t^2g,
\]
and hence, by $W(A_0)\le32\sqrt{\pi}tg$, \eqref{eq:small-t}, \eqref{eq:oneside} and~\eqref{eq:K},
\begin{align*}
 &q+\left(1+\frac{16\sqrt{\pi}(1+4a)}{a}\right)W(A_0)\\
 &\quad<\left[t^2+32\sqrt{\pi}t\left(1+\frac{16\sqrt{\pi}(1+4a)}{a}\right)\right]g\\
 &\quad<g<D(X)\le W(X).
\end{align*}
Proposition~\ref{prop:cost} now gives a nonempty set $J\subseteq\{1,\ldots,n\}$ such that the sets $B_J,U_J$ defined by~\eqref{eq:other} satisfy~\eqref{eq:ends} and
\[
 0<D(B_J)\le W(B_J)\le q<t^2g.
\]

Choose a diametral pair for $B_J$. Since $1-\frac{a}{1+4a}=\frac{1+3a}{1+4a}$ and $X=B_J\cup U_J$,
it follows from~\eqref{eq:ends} and~\eqref{eq:outside} in Lemma~\ref{lem:outside} that there exists $\mathbf{x}\in B_J\setminus U_J$ such that
\[
 \HH^1((E\setminus X)\cap B_{D(B_J)}(\mathbf{x}))>aD(B_J).
\]
Since $A_0\subseteq U_J$ and $0<D(B_J)<t^2g$, we can apply~\eqref{eq:catch} with $r=D(B_J)$ to find $1\le i\le n$ such that $\mathbf{x}\in A_i$ and $D(A_i)>D(B_J)$.
As $\mathbf{x}\notin U_J$, we have $i\in J$ by~\eqref{eq:other}. Thus $A_i\subseteq B_J$, giving the contradiction
\[
 D(B_J)<D(A_i)\le D(B_J).\qedhere
\]
\end{proof}
\Needspace{6\baselineskip}
\begin{proof}[Proof of Theorem~\ref{thm:main}]
Let $H,E$ be as in the statement of the theorem. For each $i\in\N$, let $f_i\in\Lip([0,1],H)$.
Denote by $\mathcal R$ the family of all sets $\bigcup\limits_{i=1}^\infty f_i([0,1])$ obtained in this way. As each $f_i([0,1])$ is compact, every $R\in\mathcal R$ is Borel. Set
\[
 q\triangleq\sup\limits_{R\in\mathcal R}\HH^1(E\cap R),
\]
so that $0\le q\le\HH^1(E)<\infty$.
For each $j\in\N$, choose $R_j\in\mathcal R$ such that $\HH^1(E\cap R_j)>q-\frac{1}{j}$. Since $\mathcal R$ is closed under countable unions,
\begin{equation}\label{eq:maximal-cover}
 R_*\triangleq\bigcup\limits_{j=1}^\infty R_j\in\mathcal R,\qquad
 q=\lim\limits_{j\to\infty}\HH^1(E\cap R_j)\le\HH^1(E\cap R_*)\le q.
\end{equation}
If $q=\HH^1(E)$, then $\HH^1(E\setminus R_*)=0$, and Proposition~\ref{prop:interval}~\ref{it:interval-rect} shows that $E$ is countably $1$-rectifiable.
Suppose that $q<\HH^1(E)$ and set $P\triangleq E\setminus R_*$. Then $P$ is Borel and
\[
 \HH^1(P)=\HH^1(E)-q>0.
\]
For every $f\in\Lip([0,1],H)$ we have $R_*\cup f([0,1])\in\mathcal R$, so~\eqref{eq:maximal-cover} gives
\[
 0\le\HH^1(P\cap f([0,1]))
 =\HH^1\bigl(E\cap(R_*\cup f([0,1]))\bigr)-\HH^1(E\cap R_*)\le q-q=0.
\]
Thus $P$ is purely $1$-unrectifiable by Proposition~\ref{prop:interval}~\ref{it:interval-pure}.

Proposition~\ref{prop:density} applied to $P$ and $E$ gives a compact doubling set $K\subseteq P$ of positive measure and constants $M\ge2$ and $c,h>0$.
Since $K\subseteq P$, the set $K$ is purely $1$-unrectifiable and $0<\HH^1(K)<\infty$. The finite Borel measure $\eta\triangleq\HH^1|_{E\setminus K}$ satisfies $\eta(K)=0$.
Applying Lemma~\ref{lem:partition} with these values of $M,c,h$, we obtain nonempty compact sets $K^0,K^1$ and points $\mathbf{a}\in K^0$, $\mathbf{b}\in K^1$ such that
\[
 K=K^0\mathbin{\dot\cup}K^1,\qquad
 0<g\triangleq d(\mathbf{a},\mathbf{b})=\dist(K^0,K^1)<h.
\]
By~\eqref{eq:lower} and~\eqref{eq:partition},
\[
 cg\le\HH^1\bigl((E\setminus K)\cap B_{Mg}(\mathbf{a})\bigr)
 =\eta(B_{Mg}(\mathbf{a}))<cg,
\]
a contradiction. Hence $q=\HH^1(E)$, and $E$ is countably $1$-rectifiable.
\end{proof}

\Needspace{6\baselineskip}

\section{An open problem}\label{sec:open}

Let $c_0$ denote the Banach space of real sequences converging to zero, equipped with the supremum norm.
In the preprint version of this paper~\cite[p.~3, Theorem~1.3, and \S\,4]{WZ}, we constructed a purely $1$-unrectifiable compact set $E\subseteq c_0$ such that
\[
 0<\HH^1(E)<\infty,\qquad
 \inf\limits_{\mathbf{x}\in E}\Theta_*^1(E,\mathbf{x})>\frac{1}{2}.
\]
Thus Theorem~\ref{thm:main} fails in $c_0$.

In a manuscript posted on GitHub after our preprint appeared, Stone Mathematical Research~\cite[p.~1, Theorem~1]{SMR} extended Theorem~\ref{thm:main} to the following two classes of real Banach spaces $X$.
\begin{itemize}
 \item The space $X$ admits a linear isometric embedding into a real $L^p(\Omega,\mu)$ space for some $1<p\le2$ and some measure space $(\Omega,\mu)$.
 \item The space $X$ is finite-dimensional and admits a linear isometric embedding into a real $L^1(\Omega,\mu)$ space for some measure space $(\Omega,\mu)$.
\end{itemize}
In particular, the second class contains all two-dimensional real normed spaces.

Using the metric space we constructed in~\cite[p.~51, Proposition~4.4, and pp.~59--60, proof of Theorem~1.3]{WZ}, Blake Stone~\cite[p.~2, Theorem~2]{Stone} gave finite-dimensional counterexamples.
More precisely, for some $N\in\N$ there is a counterexample in $\ell_\infty^N$.
For the same $N$ there are also counterexamples in $\ell_p^N$ for all sufficiently large finite $p$.
Thus on the same vector space $\R^N$, the conclusion of Theorem~\ref{thm:main} holds for the Euclidean norm and fails for the supremum norm.

This dependence on the norm suggests the following problem in the geometry of Banach spaces.

\begin{problem}\label{prob:banach}
Let $(X,\norm{\cdot}_X)$ be a real or complex Banach space.
Find a necessary and sufficient geometric condition on the norm $\norm{\cdot}_X$ for the following implication to hold for every Borel set $E\subseteq X$ with $\HH^1(E)<\infty$.
If
\[
 \Theta_*^1(E,\mathbf{x})>\frac{1}{2}
 \quad\text{for $\HH^1$-almost every $\mathbf{x}\in E$,}
\]
then $E$ is countably $1$-rectifiable.
\end{problem}

\Needspace{6\baselineskip}
\phantomsection
\section*{AI use declaration}
\addcontentsline{toc}{section}{AI use declaration}

We wrote this paper ourselves.
We gradually developed our proof strategy through repeated discussions with AI tools.
We also used AI tools to search the literature, check the bibliographic information and proofread the entire manuscript.
We take full responsibility for the contents of this paper.

\Needspace{6\baselineskip}
\begingroup
\small
\phantomsection

\endgroup

\Needspace{6\baselineskip}
\bigskip
\noindent
\begin{minipage}[t]{0.50\linewidth}
\small
\textsc{Zhouzhe Wang}\\
Beijing International Center\\
for Mathematical Research\\
Peking University\\
Beijing 100871, China\\
\href{mailto:wangzhouzhe@pku.edu.cn}{\texttt{wangzhouzhe@pku.edu.cn}}
\end{minipage}
\hfill
\begin{minipage}[t]{0.47\linewidth}
\small
\textsc{Shiliang Zhao}\\
School of Mathematics\\
Sichuan University\\
Chengdu 610064, China\\
\href{mailto:zhaoshiliang@scu.edu.cn}{\texttt{zhaoshiliang@scu.edu.cn}}
\end{minipage}
\end{document}